\documentclass[11pt,a4paper]{article}
\newcommand{\TemplateStyle}{manuscript}
\expandafter\def\csname ver@esint.sty\endcsname{2099/01/01}
\providecommand{\TemplateStyle}{manuscript}
\usepackage{etoolbox}
\newif\ifTemplateManuscript
\newif\ifTemplateProject
\newif\ifTemplateChinese
\ifdefstring{\TemplateStyle}{manuscript}{\TemplateManuscripttrue}{%
  \ifdefstring{\TemplateStyle}{project}{\TemplateProjecttrue}{%
    \ifdefstring{\TemplateStyle}{chinese}{\TemplateChinesetrue}{%
      \PackageError{layout_settings}{Unknown TemplateStyle}{Use manuscript, project, or chinese.}}}}
\providecommand{\ProjectHeader}{Research Plan}
\providecommand{\TemplateLegacyMath}{true}

\usepackage{iftex}
\ifPDFTeX
  \usepackage[utf8]{inputenc}
  \usepackage{CJKutf8}
\else
  \ifXeTeX
    \usepackage{fontspec}
    \usepackage{xeCJK}
    \IfFontExistsTF{DFKai-SB}
      {\setCJKmainfont{DFKai-SB}[AutoFakeBold=2]
       \setCJKsansfont{DFKai-SB}[AutoFakeBold=2]}
      {\IfFontExistsTF{BiauKai}
        {\setCJKmainfont{BiauKai}[AutoFakeBold=2]
         \setCJKsansfont{BiauKai}[AutoFakeBold=2]}
        {
         \IfFileExists{fonts/bkai00mp.ttf}{%
           \setCJKmainfont{bkai00mp.ttf}[Path=fonts/,AutoFakeBold=2,AutoFakeSlant=.2]
           \setCJKsansfont{bkai00mp.ttf}[Path=fonts/,AutoFakeBold=2,AutoFakeSlant=.2]
         }{%
           \IfFontExistsTF{AR PL KaitiM Big5}{%
             \setCJKmainfont{AR PL KaitiM Big5}[AutoFakeBold=2,AutoFakeSlant=.2]
             \setCJKsansfont{AR PL KaitiM Big5}[AutoFakeBold=2,AutoFakeSlant=.2]
           }{\PackageError{layout_settings}{Traditional Chinese font missing}{%
             Upload the supplied fonts folder, or compile with pdfLaTeX.}}}}}
  \else
    \PackageError{layout_settings}{Unsupported engine}{Use pdfLaTeX or XeLaTeX.}
  \fi
\fi
\ifPDFTeX
  \AtBeginDocument{\begin{CJK*}{UTF8}{bkai}}
  \AtEndDocument{\clearpage\end{CJK*}}
\fi

\usepackage{amsmath}
\usepackage{amsfonts}
\usepackage{amssymb}
\usepackage{amsthm}
\usepackage{bbm}
\usepackage{esint}
\usepackage{mathrsfs}

\usepackage[
    a4paper,
    left=3.18cm,
    right=3.18cm,
    top=2.54cm,
    bottom=2.54cm
]{geometry}
\usepackage{setspace}
\usepackage{enumitem}
\usepackage{comment}
\usepackage{lineno}

\usepackage{xcolor}
\usepackage{graphicx}
\ifPDFTeX\usepackage{epstopdf}\fi
\usepackage{overpic}
\usepackage{subcaption}
\usepackage{tikz}

\usepackage{booktabs}
\usepackage{multirow}
\usepackage{rotating}
\usepackage{algorithm}
\usepackage{algpseudocode}

\ifTemplateManuscript
\usepackage{titling}

\usepackage{authblk}
\usepackage[nottoc,numbib]{tocbibind}
\fi
\usepackage{titlesec}
\usepackage{array,tabularx,float,fancyhdr,lastpage}
\ifTemplateChinese\usepackage{microtype}\fi

\usepackage{hyperref}
\usepackage[nameinlink]{cleveref}

\definecolor{trueblue}{rgb}{0.0, 0.45, 0.81}
\definecolor{lightgoldenrodyellow}{rgb}{0.98, 0.98, 0.82}
\definecolor{uclablue}{rgb}{0.33, 0.41, 0.58}
\definecolor{darkcerulean}{rgb}{0.03, 0.27, 0.49}
\definecolor{carnelian}{rgb}{0.7, 0.11, 0.11}
\definecolor{lightgray}{rgb}{.25,.25,.25}
\definecolor{midgray}{rgb}{.6,.6,.6}
\definecolor{bleudefrance}{rgb}{0.19, 0.55, 0.91}
\definecolor{columbiablue}{rgb}{0.61, 0.87, 1.0}
\definecolor{oxfordblue}{rgb}{0.0, 0.13, 0.28}
\definecolor{yaleblue}{rgb}{0.06, 0.3, 0.57}
\definecolor{harvardcrimson}{rgb}{0.79, 0.0, 0.09}
\definecolor{burgundy}{rgb}{0.50, 0.0, 0.13}
\definecolor{forestgreen}{rgb}{0.0, 0.35, 0.18}
\definecolor{darkelectricblue}{rgb}{0.33, 0.41, 0.47}
\definecolor{babyblueeyes}{rgb}{0.63, 0.79, 0.95}
\definecolor{ceruleanblue}{rgb}{0.16, 0.32, 0.75}
\definecolor{sphereblue}{RGB}{129,159,247}
\definecolor{bananayellow}{rgb}{1.0, 0.88, 0.21}
\definecolor{MSBlue}{rgb}{.204,.353,.541}

\numberwithin{equation}{section}
\numberwithin{figure}{section}
\theoremstyle{plain}
\newtheorem{theorem}{\sffamily Theorem}
\newtheorem{corollary}[theorem]{\sffamily Corollary}
\newtheorem{lemma}[theorem]{\sffamily Lemma}

\setlist[enumerate]{leftmargin=.5in}
\setlist[itemize]{leftmargin=.5in}

\graphicspath{{images/}{./}}
\usetikzlibrary{
    arrows.meta,
    calc,
    positioning,
    angles,
    quotes,
    intersections,
    3d,
    perspective,
    decorations.pathreplacing,
    decorations.markings
}

\newlength{\Oldarrayrulewidth}

\hypersetup{
    colorlinks=true,
    allcolors=trueblue,
    hypertexnames=false
}
\crefname{section}{section}{sections}
\crefname{subsection}{subsection}{subsections}
\Crefname{section}{Section}{Sections}
\Crefname{subsection}{Subsection}{Subsections}
\Crefname{figure}{Figure}{Figures}
\Crefname{corollary}{Corollary}{Corollary}

\titleformat*{\section}{\Large\bfseries\sffamily\color{black}}
\titleformat*{\subsection}{\large\bfseries\sffamily\color{black}}
\titleformat*{\subsubsection}{\bfseries\sffamily\color{black}}

\makeatletter
\def\@fnsymbol#1{\ensuremath{\ifcase#1\or \dagger\or \ddagger\or
   \mathsection\or \mathparagraph\or \|\or **\or \dagger\dagger
   \or \ddagger\ddagger \else\@ctrerr\fi}}
\makeatother
\ifTemplateManuscript
\makeatletter
\posttitle{\par\end{center}\vskip 0.2em}
\renewcommand{\maketitlehookc}{\ifx\@date\@empty\predate{}\postdate{}\fi}

\makeatother
\fi

\newcommand{\argmin}{\operatornamewithlimits{argmin}}

\ifdefstring{\TemplateLegacyMath}{true}{%
\def\0{\mathbf{0}}
\def\1{\mathbf{1}}
\def\a{\mathbf{a}}

\def\f{\mathbf{f}}
\def\g{\mathbf{g}}

\def\p{\mathbf{p}}
\def\r{\mathbf{r}}

\def\x{\mathbf{x}}
\def\y{\mathbf{y}}

\def\R{\mathbb{R}}

\def\E{\mathcal{E}}

\def\M{\mathcal{M}}
\def\N{\mathcal{N}}

\def\sE{\mathscr{E}}

\def\d{\mathrm{d}}

\def\rS{\mathrm{S}}

\def\tr{{\mathrm{tr}}}

\def\btau{{\boldsymbol{\tau}}}
\def\brho{{\boldsymbol{\rho}}}

\def\Mh{\mathcal{M}_h}

\def\Div{\mathrm{div}}

\ifTemplateProject\fi
}{}
\definecolor{heading}{RGB}{42,68,86}
\definecolor{placeholdergray}{RGB}{90,90,90}

\ifTemplateProject
  \setlist[itemize]{leftmargin=2.2em,itemsep=0.25em,topsep=0.35em}
  \setlist[enumerate]{leftmargin=2.4em,itemsep=0.25em,topsep=0.35em}
  \titleformat{\section}{\Large\bfseries\sffamily}{\thesection.}{0.7em}{}
  \titlespacing*{\section}{0pt}{1.2em}{0.65em}
  \titleformat{\subsection}{\large\bfseries\sffamily}{\thesubsection}{0.65em}{}
  \titlespacing*{\subsection}{0pt}{1em}{0.45em}
  \titleformat{\subsubsection}{\normalsize\bfseries\sffamily}{\thesubsubsection}{0.6em}{}
  \titlespacing*{\subsubsection}{0pt}{0.8em}{0.3em}
  \hypersetup{allcolors=trueblue}
\fi
\ifTemplateChinese
  \setlist[itemize]{leftmargin=2.2em,itemsep=0.2em,topsep=0.25em}
  \titleformat{\section}{\large\bfseries\color{heading}}{\thesection.}{0.55em}{}
  \titlespacing*{\section}{0pt}{1.05em}{0.35em}
  \hypersetup{allcolors=trueblue}

\fi

\usepackage{mathtools}
\crefname{assumption}{Assumption}{Assumptions}

\def\sE{\mathcal{E}}

\newcommand{\av}[1]{\overline{#1}}
\tikzset{>=Latex,
  flowbox/.style={draw=black!70,fill=gray!8,align=center,inner sep=6pt,font=\small},
  track/.style={draw=black,line width=.9pt},
  hint/.style={draw=black!45,dashed}}

\title{\LARGE\bfseries\sffamily Convergence of Discrete Authalic Flow to Area-Preserving Diffeomorphisms}
\author{\sffamily Shu-Yung Liu\thanks{Department of Mathematics, National Taiwan Normal University, Taipei, Taiwan.
  Email: \href{mailto:lii227857@gmail.com}{lii227857@gmail.com}.}}
\date{}
\hypersetup{pdftitle={Convergence of Discrete Authalic Flow to Area-Preserving Diffeomorphisms},pdfauthor={Shu-Yung Liu}}

\begin{document}
\maketitle

\begin{abstract}
	Computing area-preserving parameterizations of triangular meshes is an essential task in geometry processing. However, it remains unclear whether the maps computed by most methods converge to an area-preserving diffeomorphism as the mesh is refined. In this work, we study this problem for the discrete authalic flow on closed surfaces, an algorithm based on the gradient flow of a discrete stretch energy, discretized in time. We first show that its smooth counterpart, a gradient flow of diffeomorphisms, converges at an exponential rate to an area-preserving diffeomorphism. We then show that, on any finite time interval, the discrete flow stays close to its smooth counterpart, with an error that vanishes as the mesh is refined but may grow exponentially in time. Consequently, when the discrete authalic flow is stopped at a time that grows logarithmically as the mesh is refined, the computed maps converge to an area-preserving diffeomorphism.
	

\end{abstract}

\section{Introduction}
\label{sec:intro}
Surface parameterization is an essential task in geometry processing. For example, in texture mapping, we require a parameterization that sends a surface onto a canonical domain, and thus the texture can be attached to the domain and then mapped back to the surface. Other applications include surface registration~\cite{LuLW13, LuLY14, ChLL15, YuLW17}, brain flattening~\cite{HaAT00, AnHT99}, and remeshing~\cite{JiGH18, ZeGu13}. Detailed reviews can be found in~\cite{FlHo05, ShPR06}.

To facilitate these downstream tasks, it is crucial to minimize geometric distortion as much as possible. In particular, for applications of shape analysis via spherical harmonics~\cite{BrGK95, StOX06}, area preservation is important to keep the uniform sampling of vertices on the sphere. Such shape analysis has been applied to medical imaging, such as brain ventricles in twins~\cite{GeSJ01}, the hippocampus in schizophrenia~\cite{StLP04}, and hippocampal shape features in Alzheimer’s disease~\cite{GeCC09}.

Many methods for computing area-preserving parameterizations have been developed. In smooth geometry, the existence of area-preserving diffeomorphisms was established by Moser~\cite{Mose65} on closed surfaces and extended to surfaces with boundary by Banyaga~\cite{Bany1974} and with corners by Bruveris et al.~\cite{Bruv18}, by constructing a flow via the Lie derivative. Zou et al.~\cite{ZoHG11} discretize such Lie advection on triangular meshes with a velocity field obtained from a Poisson problem. On the other hand, Lee and Kazhdan~\cite{LeKa19} apply such a flow on spherical domains, whereas Dominitz and Tannenbaum~\cite{DoTa10} compute area-preserving maps via a gradient flow of optimal mass transport. In contrast, Choi and Rycroft~\cite{ChRy18} instead consider the flow on the parameter domain, called the density-equalizing map, which deforms the area ratio via heat diffusion. It has been extended to various topologies, such as the sphere~\cite{LyLC24}, the ellipsoid~\cite{LyLC26}, and the torus~\cite{YaCh26}.

However, on triangular meshes, a map is piecewise-linear, so the area ratio is piecewise-constant. The differential operator on the area ratio thus requires interpolating the area ratio into a piecewise-linear function, which may introduce additional interpolation errors. Therefore, Gu et al.~\cite{GuLS16} directly consider the  optimal transport and the Monge--Amp\`ere equation in the discrete case. They establish the variational principle by convex analysis, which has then been applied to area-preserving parameterization onto the disk~\cite{ZhSG13} and the unit sphere~\cite{NaSZ17, CuQW19}. In addition, there are other methods that minimize area distortion on triangular meshes, including intrinsic parameterization~\cite{DeMA02}, $L^2$-stretch minimization~\cite{YoBS04}, Tutte regularization~\cite{KeXY22}, stretch energy minimization~\cite{YuLW19, Yueh23, YuLL19, YuLL20, SuYu24}, and authalic energy minimization~\cite{LiYu24, LiYu26}.

While the discrete formulation achieves good area preservation on triangular meshes in practice, for most methods, whether it approaches the true area-preserving diffeomorphism on smooth manifolds is still unclear. Liu et al.~\cite{LiKY26} tried to address this question by studying stretch energy minimization. They first extend the discrete stretch energy from triangular meshes to stretch energy on diffeomorphisms, and then compare the optimal values of both energy functionals. Moreover, Liu~\cite{Liu26} compares the mappings rather than functional values and establishes the $\Gamma$-convergence of the discrete stretch energy to its relaxation.

Nonetheless, these works only focus on the minimization of functionals, yet whether the output mappings of an algorithm actually approach the area-preserving diffeomorphism is still unclear. In this work, we study this problem via the algorithm proposed in~\cite{LiKY26}, called the discrete authalic flow, and consider only closed, connected, compact surfaces. We select this algorithm as our target because it has a corresponding flow for diffeomorphisms on smooth surfaces. Therefore, the algorithm can be compared with its smooth counterpart on finite time intervals, while the smooth flow itself converges to an area-preserving diffeomorphism.

\subsection{Main results}
\label{sec:main_results}
Let $\M$ and $\N$ be two closed, connected, compact surfaces, and $f:\M \to \N$ be a diffeomorphism. Under triangular discretization, let $\Mh$ be a triangular mesh approximating $\M$ with maximal edge length $h$, and let $\widehat f:\Mh\to\R^3$ be a piecewise-linear map, initialized by $\widehat f(v_i) = f(v_i)$, so $\widehat f(\Mh)$ is still a triangular mesh.

The authalic flow proposed in~\cite{LiKY26} is a flow $V_t$ for diffeomorphisms that drives $f_t$ toward an area-preserving (authalic) diffeomorphism. It can be discretized in space and time, which is called the discrete authalic flow. So, the diffeomorphism $f_t$ follows the velocity of the flow, whereas the piecewise-linear maps follow the direction of the discrete flow $p^{(k)}$:
\[
\partial_t f_t = V_t \circ f_t, \qquad \widehat f^{(k+1)} = \Pi_\N \big( \widehat f^{(k)} + p^{(k)} \big),
\]
 where $\Pi_\N$ is the projection of vertices onto the surface $\N$.

In this paper, we show that the diffeomorphism $f_t$ converges to an area-preserving diffeomorphism $f_\infty$ with exponential decay, whereas the error between it and the discrete flow may grow exponentially. More precisely, letting $\widehat f_\M = \widehat f \circ \Pi_\M^{-1}:\M\to \R^3$, we prove
\begin{equation*} 
	\|f_t -  f_\infty \|_{C^k(\M)} \leq C e^{-ct}, \qquad 
	\sup_{t\leq T} \| \widehat f_\M - f_t\|_{L^2(\M)}^2 \leq  Ce^{CT} h^2 + Ch^2.
\end{equation*}
This allows us to establish the convergence of the output map of the discrete authalic flow $\widehat f_\M$ to the area-preserving diffeomorphism $f_\infty$. We set $T = \gamma \log(1/h)$ for some sufficiently small $\gamma>0$, and hence
\begin{equation*} 
\widehat f_\M |_{t = T} \; 
\xrightarrow[~ 
h \to 0
~]{L^2(\M)} \; f_\infty;
\end{equation*}
see Theorem~\ref{thm:main} and Theorem~\ref{thm:conv}.

\subsection{Outline of the proof}
\label{sec:proof_idea}
By the triangle inequality, for any $T>0$,
\begin{equation*} \label{eq:goal}
\| \widehat f_\M - f_\infty \|_{L^2(\M)} \leq 
\| \widehat f_\M - f_T \|_{L^2(\M)} + \| f_T - f_\infty \|_{L^2(\M)}. 
\end{equation*}
The second term is addressed in Section~\ref{sec:smooth}, where we show that the area ratio along the smooth flow satisfies a nonlinear diffusion equation, which leads to the exponential convergence of $f_T$.

For the first term, we bound it in terms of the difference between the discrete and smooth velocities in Section~\ref{sec:discrete}. We then develop a discrete relative entropy in Section~\ref{sec:discrete_relative_entropy} to control this velocity difference. Finally, we establish the convergence in Section~\ref{sec:main} by balancing the two terms.

\section{Smooth authalic flow for diffeomorphisms}
\label{sec:smooth}
Consider two smooth surfaces $\M$ and $\N$ that are closed, connected, and oriented. The stretch energy \cite{LiKY26} is defined as 
\begin{equation*}  
\E_\rS(f) = \int_\M J^2_f \, \d A_\M, \qquad J_f = f^* \d A_\N / \,\d A_\M. 
\end{equation*}
Under the normalization of the total area
\[
|\M|:= \int_\M 1\,\d A_\M = \int_\M J_f \, \d A_\M =: |\N|,
\]
the stretch energy measures the $L^2$-distortion of $J_f$:
\begin{equation*}
	\sE_\rS(f)-|\M| = \int_\M J_f^2\,\d A_\M-2\int_\M J_f\,\d A_\M+\int_\M1\,\d A_\M=\|J_f-1\|_{L^2(\M)}^2\geq0,
\end{equation*}
and equality holds if and only if $J_f = 1$, i.e., $f$ is area-preserving.

We denote the pushforward area ratio by 
\[
\rho_f := J_f \circ f^{-1}.
\]
The variation of $\E_\rS$ along a vector field $V$ on $\N$ is 
\begin{align*}
	\mathrm D\tfrac12\mathcal E_\mathrm S(f)[V\circ f]
	&=\int_\M J_f\,(\mathrm DJ_f)[V\circ f]\,\mathrm dA_\M\\
	&=\int_\M J_f^{\,2}\,(\operatorname{div}V\circ f)\,\mathrm dA_\M
	=\int_\N\rho_f\,\operatorname{div}V\,\mathrm dA_\N .
\end{align*}
Thus, the product rule and the divergence theorem give
\[
\mathrm{D} \tfrac{1}{2}\E_\rS(f)[V\circ f] 
= -\int_\N \langle \nabla \rho_f,\, V \rangle \, \d A_\N
= -\int_\M \big\langle \nabla \rho_f \circ f,\, V \circ f \big\rangle \, J_f \, \d A_\M 
\]
Therefore, the negative $L^2$ gradient of $\tfrac{1}{2} \E_\rS$ is 
\[
V = \rho_f \, \nabla \rho_f = \nabla (\tfrac{1}{2}\rho_f^2), 
\]
and the $L^2$-gradient flow of $\tfrac{1}{2}\E_\rS$ is 
\begin{equation}
	\partial_t f_t = V_t\circ f_t, \qquad V_t=\rho_t\nabla \rho_t, \qquad \rho_t = J_{f_t} \circ f_t^{-1}.
	\label{eq:smooth-flow}
\end{equation}
Along the $L^2$ gradient flow, we have
\begin{align}
	\partial_t \, \tfrac{1}{2}\sE_\rS(f_t) 
	&= - \int_\M \|V_t \circ f_t\|^2 \,\d A_\M 
	= -\int_\N \rho_t \| \nabla\rho_t \|^2  \, \d A_\N \leq 0, \label{eq:flow_area_infty}
\end{align}
and the equality holds if and only if $\rho_t$ is constant, which implies $\rho_t = J_{f_t} = 1$ under $|\M| = |\N|$, i.e., $f$ is area-preserving.
We therefore refer to it as the authalic flow, the flow toward authalic (area-preserving) mappings.

\subsection{Exponential convergence}
\label{sec:smooth_conv}
With $u_t=\rho_t^{-1}$, the continuity equation along the flow \eqref{eq:smooth-flow} implies 
\begin{equation*}
\partial_t u_t = - \Div ( u_t V_t) = -\Div ( u_t \rho_t \nabla_\N \rho_t ) = -\Delta \rho_t.
\end{equation*} 
By the chain rule, we have $\nabla u_t = - \rho_t^{-2} \nabla \rho_t$ and $\partial_t u_t = -\rho_t^{-2}\, \partial_t \rho_t$. Thus,
\begin{equation}\label{eq:diffuse_u}
	\partial_t u_t =  \Div(\rho_t^2 \nabla u_t),\qquad 
	\partial_t \rho_t  = \rho_t^2 \Delta \rho_t.
\end{equation} 
Hence, the authalic flow acts on $\rho_t$ as a heat diffusion, which smooths the area ratio toward heat equilibrium. Since $\rho_t^2 > 0$, by the maximum principle,
\begin{equation}\label{eq:max_principle}
	\rho_{\min} := \min_\N \rho_0 \leq \rho_t \leq \max_\N \rho_0 =: \rho_{\max}.  
\end{equation}
This gives the following estimate.

\begin{lemma}\label{lem:density}
	Suppose $\M$ and $\N$ are closed, connected, and oriented smooth surfaces such that $|\M| = |\N|$, and $f_0:\M\to\N$ is an orientation-preserving diffeomorphism. 
	Then, \eqref{eq:diffuse_u} with $\rho_0 = J_{f_0}\circ f_0^{-1}$ has a unique global smooth solution $\rho_t$, 
	and for every $k \geq 0$,
	\[
	\|\rho_t-1\|_{C^k(\N)}+\|V_t\|_{C^k(\N)}\leq C_ke^{-ct}
	\]
	for some $C_k >0$.
\end{lemma}

\begin{proof}
Since $\rho_t^2$ in the left equation of \eqref{eq:diffuse_u} is bounded, $u_t$ is H\"older continuous~\cite{Lieb96} 
\[
|u_t(x)-u_t(y)| \leq  C|x-y|^{\alpha}, \qquad \alpha \in (0,1).
\]
This in turn gives the estimates on $\rho_t$ and $\rho_t^2$
\begin{align*}
|\rho_t(x) - \rho_t(y)|& = \frac{|u_t(y) - u_t(x)|}{u_t(x) \,u_t(y)} \leq \rho_{\max}^2 C |x - y|^{\alpha}, \\
|\rho_t^2(x) - \rho^2_t(y)| &\leq 2  \rho_{\max} \,|\rho_t(x)-\rho_t(y)| \leq 2C \rho_{\max}^3 \, |x - y|^\alpha.
\end{align*}
Hence, $\rho_t^2$ is H\"older continuous, so the Schauder estimates~\cite{Lieb96} for the right equation of \eqref{eq:diffuse_u} give
\[
\sup_{t\geq0}\|\rho_t\|_{C^{2,\alpha}}\leq C.
\]
By the product rule, we can repeat the Schauder estimates for higher-order derivatives, which gives
\begin{equation}\label{eq:uniform-bounds}
	\sup_{t\geq0}\|\rho_t\|_{C^k}\leq C_k.
\end{equation}
Since these bounds do not depend on $t$, the local smooth solution of \eqref{eq:diffuse_u}~\cite{Lieb96} can be continued to all $t\geq0$.

Next, by the left equation of \eqref{eq:diffuse_u}, we have
\begin{align*}
\frac{1}{2} \frac{\d}{\d t} \|u_t-1\|_{L^2(\N)}^2
&= \int_\N (u_t - 1) \, \partial_t u_t\, \d A_\N
 = \int_\N (u_t-1) \, \Div \big( \rho_t^2 \nabla u_t \big) \,\d A_\N.
\end{align*}
Using integration by parts and the divergence theorem gives
\begin{equation}  \label{eq:decay_u_1}
\frac{1}{2} \frac{\d}{\d t} \|u_t-1\|_{L^2(\N)}^2 = - \int_\N \rho_t^2 |\nabla u_t|^2 \, \d A_\N.
\end{equation}
Since $u_t - 1$ has zero mean, Poincar\'e's inequality implies
\[
\|u_t - 1\|_{L^2(\N)}^2 \leq C \int_\N | \nabla u_t|^2 \, \d A,
\]
which gives the estimate
\[
\frac{\rho_{\min}^2}{C}\|u_t - 1\|_{L^2(\N)}^2 \leq   \rho_{\min}^2 \int_\N |\nabla u_t|^2 \,\d A_\N  \leq \int_\N \rho_t^2 \, |\nabla u_t|^2 \,\d A_\N .
\]
Substituting \eqref{eq:decay_u_1} into it, we obtain
\[
\frac{\d}{\d t} \|u_t-1\|_{L^2(\N)}^2 \leq -\frac{2\rho_{\min}^2}{C} \|u_t - 1\|_{L^2(\N)}^2,
\]
which gives the exponential decay in $L^2$ with $c=\rho_{\min}^2/C$:
\begin{equation}  \label{eq:decay_u}
\|u_t - 1\|_{L^2(\N)}^2 \leq e^{-2ct} \|u_0 - 1\|_{L^2(\N)}^2.
\end{equation}
This in turn gives the estimate of $\rho_t$ by $\rho_t - 1 = -\rho_t (u_t - 1)$
\begin{equation} \label{eq:decay_rho}
\begin{aligned}
\|\rho_t - 1\|_{L^2(\N)}^2 &\leq \rho_{\max}^2 \, \|u_t - 1\|^2_{L^2(\N)} \leq \rho_{\max}^2 \, e^{-2ct} \,\|u_0 - 1\|_{L^2(\N)}^2 \\
&\leq \frac{\rho_{\max}^2}{\rho_{\min}^2} \, e^{-2ct} \,\|\rho_0 - 1\|_{L^2(\N)}^2 \leq C e^{-2ct}.
\end{aligned}
\end{equation}

Finally, applying the estimates for parabolic equations, we have
\[
\| u_t - 1\|_{C^k(\N)} \leq C \bigg( \int_{t-1}^t \| u_s - 1\|_{L^2(\N)}^2 \, \d s \bigg)^{1/2}.
\]
Using the bound in \eqref{eq:decay_u} on the right-hand side, we obtain
\[
\|u_t - 1\|_{C^k(\N)} \leq C e^{-ct}.
\]
This in turn gives the estimate of $\rho_t$ by $\rho_t - 1 = -\rho_t (u_t - 1)$:
\[
\|\rho_t-1\|_{C^k}\le C_k\,\|\rho_t\|_{C^k}\,\|u_t-1\|_{C^k}\le C_ke^{-ct},
\]
and the estimate of $V_t = \rho_t \, \nabla (\rho_t -1)$
\[
\|V_t\|_{C^k}\le C_k\,\|\rho_t\|_{C^k}\,\|\rho_t-1\|_{C^{k+1}}\le C_ke^{-ct}.
\]
\end{proof}

With the estimate on the velocity field, we can then estimate the map.

\begin{theorem}\label{thm:smooth}
Let $\M,\N$ be smooth, closed, connected, oriented surfaces of equal area, and let $f_0$ be an orientation-preserving diffeomorphism. There exists a unique global smooth solution of~\eqref{eq:smooth-flow} whose limit is an area-preserving diffeomorphism $f_\infty:\M\to\N$ such that
\[
\|f_t-f_\infty\|_{C^k(\M)}\leq C_k e^{-ct}
\]
for $k\geq0$ and some $C_k > 0$.
\end{theorem}

\begin{proof}
By the fundamental theorem on time-dependent flows \cite{Lee13}, there exists a unique flow $\Phi_t$ such that
\[
\partial_t \Phi_t = V_t \circ \Phi_t, \qquad \Phi_0 = \mathrm{id}.
\]
We then change the time variable $t \in [0,\infty)$ by 
\[
\theta = 1 - e^{-\frac{c}{2} t} \; \in [0,1),
\]
which changes the flow equation to 
\[
\frac{\d}{\d \theta} \Phi_{\theta} = W_{\theta} \circ \Phi_{\theta}, \qquad 
W_{\theta} = \frac{\d t}{\d \theta} V_t = \frac{2}{c} e^{\frac{c}{2}t} \, V_t.
\]
By Lemma~\ref{lem:density}, for every $k\geq0$,
\begin{equation}\label{eq:W-decay}
	\|W_{\theta}\|_{C^k} = \frac{2}{c} e^{\frac{c}{2}t} \, \|V_t\|_{C^k}
	\leq \frac{2C_k}{c} e^{-\frac{c}{2}t}
	= \frac{2C_k}{c}  (1-\theta),
\end{equation}
which approaches $0$ as $\theta \to 1$. We thus set $W_1 = 0$, so that $W$ and all its spatial derivatives are continuous on $[0,1]$. 
Consequently, by \cite[Chapter~V]{Hart02}, there exists $\Phi_{\theta}(y)$ for $\theta \in[0,1]$, all of whose derivatives in $y$ are continuous, and $\Phi_\infty:= \Phi_{\theta = 1}$ is smooth.

In addition, by integrating the flow equation from $\theta$ to $1$ and using~\eqref{eq:W-decay},
\[
\| \Phi_{\theta} - \Phi_\infty\|_{C^k} \leq \int_{\theta}^1 \|W_{\phi} \circ \Phi_{\phi} \|_{C^k} \, \d \phi \leq C \int_{\theta}^1 (1 -\phi) \, \d \phi = \frac{C}{2} e^{-ct}.
\]
Consequently, composing with $f_0$ gives
\[
\| f_t - f_\infty \|_{C^k} = \| \Phi_t \circ f_0 - \Phi_\infty \circ f_0\|_{C^k} \leq C e^{-ct}.
\]
Notice that the area ratio $ J_{f_t} = \rho_t\circ f_t \to 1$ as $t\to \infty$.
\end{proof}

\section{Discrete authalic flow for simplicial maps}
\label{sec:discrete}

On a computer, a smooth surface is approximated by a triangular mesh, whose vertices lie on the smooth surface. We denote the mesh approximating $\M$ by $\Mh$, where $h$ is the maximal edge length. 

We follow the assumption in \cite[Section 4]{DzEl13} that $\Mh$ lies within a tubular neighborhood of $\M$, and define the closest-point projection $\Pi_\M$ on this neighborhood by
\[
\Pi_\M(p) := \argmin_{x \in \M} \|x - p\|^2
\]
If $\Pi_\M$ is bijective, any point of $\Mh$ can be represented via $\M$ as
\begin{equation}  \label{eq:close_projection}
	x = \Pi_\M(x) + s(x) \,n \big(\Pi_\M(x) \big), \qquad x \in \Mh
\end{equation}
where $s(x)$ is the signed distance and $n$ is the unit normal vector. 
In addition, we assume $\Mh$ is shape regular: there exists $C>0$ such that
\begin{equation} \label{eq:shape_regular}
	\mathrm{diam}(\tau) \leq C \, \mathrm{inrad}(\tau),\qquad \tau:\mathrm{triangles},
\end{equation}
where diam and inrad are the diameter and in-ball radius of triangle $\tau$.
By {\cite[Lemma 4.1]{DzEl13}}, these conditions ensure that the position and area are controlled by the mesh size $h$.

\begin{corollary}  \label{cor:area_change}
Let $\Mh$ be a triangular mesh approximating a closed, connected, compact surface $\M\subset \R^3$ such that $\Pi_\M$ in \eqref{eq:close_projection} is bijective and $\Mh$ is shape regular~\eqref{eq:shape_regular}. Then, for sufficiently small $h$,
\begin{equation}
	\| s(x)\|_{L^\infty(\Mh)} \leq Ch^2, \qquad 
	\| J_{\Pi_\M} - 1 \|_{L^\infty(\Mh)} \leq Ch^2.
\end{equation}
\end{corollary}

Under discretization, a diffeomorphism is also approximated by a simplicial map $\widehat f:\Mh \to \R^3$, which is affine on each triangle $\tau$, so $\widehat f(\tau)$ is still a triangle and the image $\widehat f(\Mh)$ is a triangular mesh.

A simplicial map is determined by its vertex values. In particular, given a triangle  $\tau = [v_i, v_j, v_k]$, the barycentric coordinates of its vertices are defined as 
\[
\lambda_i^\tau(p) = \frac{|[p,v_j,v_k]|}{|\tau|}, \quad 
\lambda_j^\tau(p) = \frac{|[v_i,p,v_k]|}{|\tau|}, \quad 
\lambda_k^\tau(p) = \frac{|[v_i,v_j,p]|}{|\tau|},
\]
where  $|\tau|$ denotes the area of triangle $\tau$ and they satisfy 
\begin{equation} \label{eq:barycentric_identity}
	\sum_{v_i \in \tau} \lambda_i^\tau(x) = 1, \qquad 
	\int_\tau \lambda_i^\tau(x)\,\d A = \frac{|\tau|}{3}.
\end{equation}
Since $\widehat f|_\tau$ is affine, $\widehat f(p)$ for $p \in \tau$ can be written as 
\[
\widehat f(p) = \lambda_i^\tau(p) \widehat f(v_i) + \lambda_j^\tau(p) \widehat f(v_j) + \lambda_k^\tau(p) \widehat f(v_k).
\]
Consequently, we can treat $\widehat f$ as a matrix in computation
\begin{equation*} 
\widehat{\f} = 
\begin{bmatrix}
	\widehat f(v_1)^\top\\
	\vdots\\
	\widehat f(v_m)^\top
\end{bmatrix}
 \in \R^{m \times 3}.
\end{equation*}

\subsection{Time discretization and consistency}
\label{sec:discrete_authalic_flow}
To derive the simplicial counterpart of the authalic flow, we consider the discrete stretch energy, given by
\begin{equation} \label{eq:Es_Geo}
E_\rS(\widehat f) = \int_{\Mh} J_{\widehat f}^2 \, \d A = \sum_{\tau:\mathrm{triangles}} \frac{|\widehat f(\tau)|^2}{|\tau|}.
\end{equation}
In terms of the matrix $\widehat{\f}$, the gradient of $E_\rS$ can be explicitly written as~\cite{Yueh23} 
\begin{equation} \label{eq:Es_grad}
	\nabla_{\widehat{\f}} E_\rS = 2\,\g, \qquad \g = L_\rS(\widehat f) \, \widehat{\f},
\end{equation}
in which $L_\rS$ is a weighted Laplacian matrix, defined as 
\begin{equation} \label{eq:L_S}
[L_\rS(\widehat f)\, \widehat{\f}]_i =  \sum_{\tau:\mathrm{triangles}} \frac{|\widehat f(\tau)|}{|\tau|} \sum_{[v_i,v_j]\in \tau} \frac{\cot \theta_{ij}(\widehat f) } {2} (\widehat f(v_i) - \widehat f(v_j)),
\end{equation}
where $\theta_{ij}(\widehat f)$ is the angle opposite to the edge between $\widehat f_i$ and $\widehat f_j$. 
As a result, the $L^2$-gradient flow of $\tfrac{1}{2}E_\rS$ is 
\[
\partial_t \widehat{\f}_t = - M^{-1}\g_{T\N} := - M^{-1}\, \Pi_{T\N} (\g ),
\]
where $M$ is the lumped mass matrix
\begin{equation}\label{eq:mass}
	M_{ii} = \frac{1}{3} \sum_{\tau \ni v_i} |\tau|.
\end{equation}

\begin{figure}[tb]
	\centering
	\begin{tikzpicture}[x=1cm,y=1cm,font=\small]
		\fill[gray!10] (5.6,0) rectangle (8.8,3.95);
		\draw[->,black!70] (-0.2,0)--(13.1,0) node[right] {$t$};
		\foreach \x/\lab in {0/0,1.5/t_1,2.8/t_2,5.6/t_k,8.8/t_{k+1},12/T}
		\draw (\x,0.1)--(\x,-0.1) node[below] {$\lab$};
		\draw (10.3,0.1)--(10.3,-0.1);
		\node at (4.2,-0.32) {$\cdots$};
		\node at (11.15,-0.32) {$\cdots$};
		\draw[black!80,line width=.8pt] (0,0.85) to[bend left=6] (1.5,1.12) to[bend left=6] (2.8,1.32);
		\draw[black!50,dotted,line width=.9pt] (2.8,1.32) to[bend left=4] (5.6,1.6);
		\draw[black,line width=1.3pt] (5.6,1.6) .. controls (6.333,2.467) and (7.4,2.783) .. (8.8,2.55);
		\draw[black!80,line width=.8pt] (8.8,2.55) to[bend left=6] (10.3,2.75);
		\draw[black!50,dotted,line width=.9pt] (10.3,2.75) to[bend left=4] (12,2.9);
		\foreach \x/\y in {0/0.85,1.5/1.12,2.8/1.32,5.6/1.6,8.8/2.55,10.3/2.75}{
			\draw[black!30,densely dotted] (\x,\y)--(\x,0);
			\fill (\x,\y) circle (1.7pt);
		}
		\node[left] at (0,0.85) {$\widehat{\f}^{(0)}$};
		\node[above left] at (5.6,1.6) {$\widehat{\f}^{(k)}$};
		\node[below right] at (8.8,2.55) {$\widehat{\f}^{(k+1)}$};
		\fill (6.35,2.2315) circle (1.2pt);
		\draw[->,line width=.9pt] (6.35,2.2315) -- (7.65,2.979);
		\draw[->,black!60,dashed,line width=.9pt] (6.35,2.2315) -- (7.316,3.379);
		\draw[black!70,dotted,line width=.9pt] (7.65,2.979) -- (7.316,3.379);
		\node[right,font=\footnotesize] at (7.68,2.93) {$\partial_t\widehat{\f}_t$};
		\node[right,font=\footnotesize] at (7.53,3.3) {$\mathbf r_{\g}$};
		\node[above left,font=\footnotesize,black!70,inner sep=1pt] at (7.3,3.42) {$-M^{-1}\g_{T\N}$};
		\node[font=\footnotesize] at (7.2,1.9) {$\widehat{\f}_t$};
\end{tikzpicture}
\caption{The illustration of the curve $\widehat{\f}_t$, the velocity $\partial_t\widehat{\f}_t$, and the flow $-M^{-1} \g_{T\N}$. }
\label{fig:segments}
\end{figure}
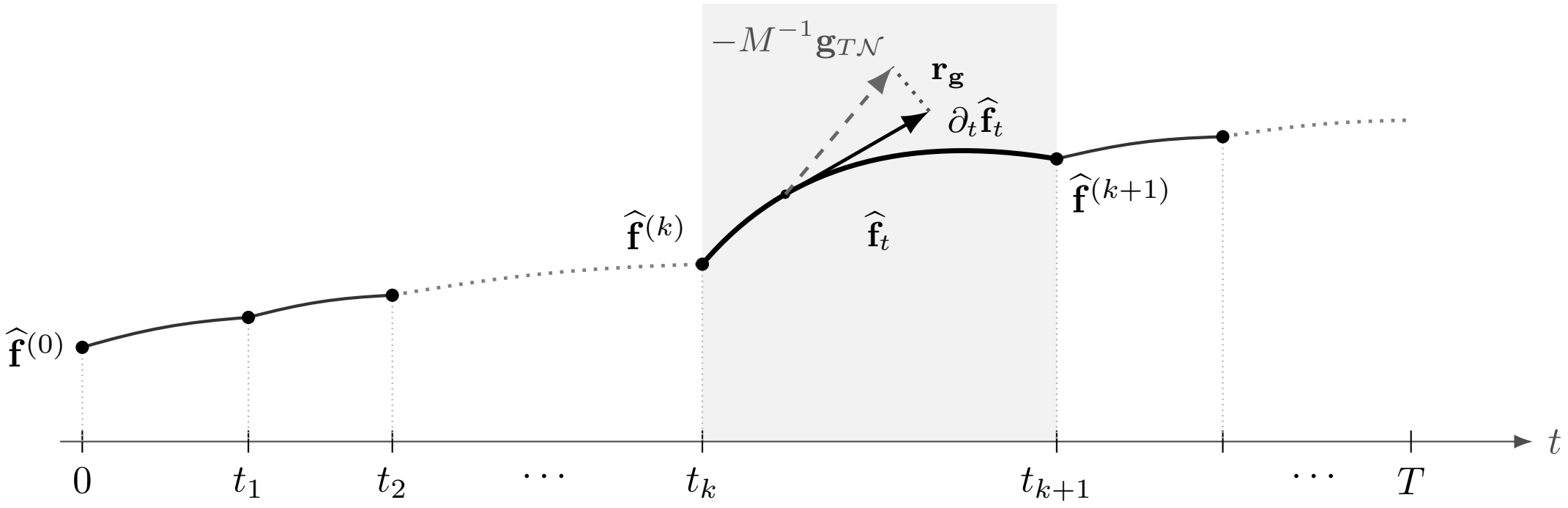

The discrete authalic flow is an algorithm that mimics the smooth authalic flow by using the $L^2$-gradient of $E_\rS$ and discretizes in time by a quasi-implicit Euler method
\begin{equation} 
	\begin{aligned}
		\Big(M + \Delta t_k\, L_\rS(\widehat f^{(k)})\Big)\y^{(k)} &= \g^{(k)}_{T\N},\\
		\widehat{\f}^{(k+1)} &= \Pi_\N\big(\widehat{\f}^{(k)} - \Delta t_k \, \Pi_{T\N} \y^{(k)} \big),  
	\end{aligned} \label{eq:discrete_flow}
\end{equation}
where $\Pi_\N$ and $\Pi_{T\N}$ are the closest-point projections onto the target surface $\N$ and its tangent space $T\N$.
We set $t_{k+1}=t_k+\Delta t_k$, $t_0 = 0$, and construct the curve generated by the discrete authalic flow on $[0,T]$ by 
\begin{equation} \label{eq:segments}
	\widehat{\f}_t=\Pi_\N\Big(\widehat{\f}^{(k)}+\frac{t-t_k}{\Delta t_k}\p^{(k)}\Big),\qquad
	\p^{(k)} = - \Delta t_k \, \Pi_{T\N} \y^{(k)}, \qquad
	t_k\leq t\leq t_{k+1}.
\end{equation}
Notice that the true $L^2$-gradient flow on that curve is $-M^{-1} \g_{T\N}$, where $\g_{T\N}$ is evaluated at $\widehat{\f}_t$. It differs from the velocity on that curve $\partial_t \widehat \f_t$ (see Figure~\ref{fig:segments}), still, the error is controllable.

\begin{lemma}\label{lem:step}
	Suppose $\Mh$ is a shape-regular triangular mesh approximating a closed, connected, compact surface $\M$ such that $\Pi_\M|_{\Mh}$ is bijective. For sufficiently small $h$, 
	\begin{equation}\label{eq:defect}
		\mathbf r_{\g}:=\partial_t\widehat{\f}_t+M^{-1}\g_{T\N},\qquad
		\|\mathbf r_{\g}\|_M\leq C  h\, \|\partial_t\widehat{\f}_t\|_M ,
	\end{equation}
	where $\g_{T\N}$ is evaluated at $\widehat{\f}_t$, and $\tau_*= \argmin|\tau|$, provided that $\Delta t_k \leq c h|\tau_*|^2$ for all $k$.
\end{lemma}

\begin{proof}
	We first provide bounds on the gradient and the Hessian matrix.
	By the definition of $E_\rS$ in \eqref{eq:Es_Geo}, its Hessian matrix $\mathrm{D}^2 E_\rS$ on each triangle is also a polynomial divided by $|\tau|$. So, since $\widehat f(v_i)$ are bounded, for any $\x \in \R^{m \times 3}$ with rows $x_i$,
	\[
	\Big|\tr \Big( \x^\top \nabla^2 E_\rS\, \x \Big) \Big|
	\leq C\sum_{\tau:\mathrm{triangles}} \frac{1}{|\tau|} \sum_{ v_i \in \tau} | x_i|^2
	\leq \frac{C}{|\tau_*|^2} \| \x\|_M^2,
	\]
	and hence
	\begin{equation}\label{eq:D2E_bound_M}
		\big\|M^{-1} \nabla^2 E_\rS \, \x \big\|_M = \big| \big(M^{-1/2} \nabla^2 E_\rS  M^{-1/2} \big)\, \big( M^{1/2} \x \big) \big| \leq \frac{C}{|\tau_*|^2} \|\x\|_M.
	\end{equation}
	In addition, since the cotangent of $L_\rS$ in \eqref{eq:L_S} can be written as 
	\[
	\cot \theta_{ij}(\widehat f) = \frac{\big( \widehat f(v_i)-\widehat f(v_k) \big) \cdot \big( \widehat f(v_j)-\widehat f(v_k) \big) }{2|\widehat f(\tau)|},
	\]
	$L_\rS$ is a polynomial in $\widehat \f$, so the same estimate holds for $L_\rS$
	\begin{equation}\label{eq:LS_bound_M}
		\big\|M^{-1} L_\rS\, \x \big\|_M   \leq \frac{C}{|\tau_*|^2} \|\x\|_M.
	\end{equation}
	Moreover, each nonzero entry of $L_\rS$ is bounded by $C/|\tau_*|$, each row of $L_\rS$ has at most $C$ nonzero entries by \eqref{eq:shape_regular}, and $M_{ii} \geq |\tau_*|/3$. So the same estimate holds at each vertex
	\begin{equation}\label{eq:LS_bound_inf}
		\max_i \big| (M^{-1} L_\rS\, \x)_i \big| \leq \frac{C}{|\tau_*|^2} \max_i |x_i|, \qquad 
		\max_i \big| (M^{-1} \g)_i \big| \leq \frac{C}{|\tau_*|^2}.
	\end{equation}
	
	By the triangle inequality, \eqref{eq:defect} is bounded by 
	\begin{equation}  \label{eq:defect_inequality}
		\|\r_\g\|_M \leq
		\bigg\| \partial_t \widehat \f  - \frac{\p^{(k)}}{\Delta t_k}\bigg\|_M + \Big\|\frac{\p^{(k)}}{\Delta t_k} + M^{-1} \g_{T\N}^{(k)} \Big\|_M + \Big\| M^{-1} \g_{T\N} -M^{-1} \g_{T\N}^{(k)} \Big\|_M
	\end{equation}
	We first estimate the second term. Since $\Pi_{T\N}$ does not increase the length,
	\begin{align}
		\bigg\| \frac{\p^{(k)}}{\Delta t_k} + M^{-1} \g_{T\N}^{(k)} \bigg\|_M
		&= \Big\| \Pi_{T\N} \big( \y^{(k)} - M^{-1} \g_{T\N}^{(k)} \big) \Big\|_M
		\leq \Big\|  \y^{(k)} - M^{-1} \g_{T\N}^{(k)}  \Big\|_M \label{eq:step_1}
	\end{align}
	By \eqref{eq:discrete_flow}, we have
	\begin{equation} \label{eq:y_Mg}
		\y^{(k)} - M^{-1} \g_{T\N}^{(k)} = -\Delta t_k \, M^{-1} L_\rS \, \y^{(k)}.
	\end{equation}
	So the Cauchy--Schwarz inequality gives
	\begin{align*}
		\| \y^{(k)}\|^2_M &\leq \|\y^{(k)}\|^2_M + \Delta t_k \, {\y^{(k)}}^\top L_\rS \, \y^{(k)} \\
		&= \langle \y^{(k)} , \, M^{-1}\g_{T\N}^{(k)} \rangle_M
		\leq \| \y^{(k)}\|_M \, \|M^{-1} \g_{T\N}^{(k)} \|_M,
	\end{align*}
	which implies $\| \y^{(k)}\|_M \leq \|M^{-1}\g_{T\N}^{(k)} \|_M$. 
	Thus, by \eqref{eq:LS_bound_M} and $\Delta t_k \leq c h|\tau_*|^2$, 
	\begin{align*}
		\Big\|  \y^{(k)} - M^{-1} \g_{T\N}^{(k)}  \Big\|_M  
		\leq 	\Delta t_k \big\| M^{-1} L_\rS\, \y^{(k)} \big\|_M \leq Ch \| \y^{(k)}\|_M 
		\leq Ch \|M^{-1}\g_{T\N}^{(k)} \|_M.
	\end{align*}
	Substituting into \eqref{eq:step_1}, we obtain
	\[
	\bigg\| \frac{\p^{(k)}}{\Delta t_k} + M^{-1} \g_{T\N}^{(k)} \bigg\|_M  
	\leq Ch\|M^{-1}\g_{T\N}^{(k)} \|_M.
	\]
	We can further use the triangle inequality to change the right-hand side
	\begin{align*}
		\Big\|M^{-1}\g_{T\N}^{(k)} \Big\|_M 
		\leq Ch \Big\|M^{-1}\g_{T\N}^{(k)} \Big\|_M  + \bigg\| \frac{\p^{(k)}}{\Delta t_k}  \bigg\|_M  \leq  2 \,  \bigg\| \frac{\p^{(k)}}{\Delta t_k}  \bigg\|_M.
	\end{align*}
	for sufficiently small $h$. Hence, we obtain the estimate on the second term
	\begin{equation} \label{eq:defect_inequality_1}
		\bigg\| \frac{\p^{(k)}}{\Delta t_k} + M^{-1} \g_{T\N}^{(k)} \bigg\|_M  
		\leq Ch 
		\bigg\| \frac{\p^{(k)}}{\Delta t_k} \bigg\|_M.
	\end{equation}

	Next, we estimate the first term of \eqref{eq:defect_inequality}. Differentiating $\widehat \f_t$ in \eqref{eq:segments} gives
	\[
	\partial_t \widehat \f_t = \mathrm{D} \Pi_\N \Big( \widehat \f^{(k)} + (t-t_k) \frac{\p^{(k)}}{\Delta t_k} \Big) \, \frac{\p^{(k)}}{\Delta t_k} .
	\]
	Also, since $\p^{(k)}$ lies in the tangent space at $\widehat \f^{(k)}$, we have
	\[
	\mathrm{D}\Pi_\N (\widehat \f^{(k)})\,\p^{(k)} = \Pi_{T\N} (\widehat \f^{(k)}) \,\p^{(k)} = \p^{(k)}
	\]
	So, we have
	\begin{align*}
	\bigg\| \partial_t \widehat \f_t - \frac{\p^{(k)}}{\Delta t_k} \bigg\|_M
	&\leq \max_i \bigg| \mathrm{D} \Pi_\N \Big( \widehat f_i^{(k)} + (t-t_k) \frac{p_i^{(k)}}{\Delta t_k} \Big) - \mathrm{D} \Pi_\N(\widehat f_i^{(k)}) \bigg| \, \bigg\|\frac{\p^{(k)}}{\Delta t_k} \bigg\|_M,
	\end{align*}
	where $\widehat f_i^{(k)}$, $p_i^{(k)}$, and $y_i^{(k)}$ denote the rows of $\widehat \f^{(k)}$, $\p^{(k)}$, and $\y^{(k)}$ at $v_i$.
	In addition, by \eqref{eq:y_Mg} and \eqref{eq:LS_bound_inf},
	\[
	\max_i |y_i^{(k)}| \leq \max_i \big|(M^{-1} \g_{T\N}^{(k)})_i\big| + \Delta t_k \frac{C}{|\tau_*|^2} \max_i |y_i^{(k)}|
	\leq \frac{C}{|\tau_*|^2} + Ch \max_i |y_i^{(k)}|,
	\]
	so $\max_i |y_i^{(k)}| \leq 2C/|\tau_*|^2$ for sufficiently small $h$, and
	\[
	\max_i |p_i^{(k)}| \leq \Delta t_k \max_i |y_i^{(k)}| \leq Ch.
	\]
	Hence, by the Lipschitz continuity of $\mathrm{D}\Pi_\N$ at each vertex, we obtain
	\begin{equation} \label{eq:defect_inequality_2}
		\bigg\|\partial_t \widehat \f_t - \frac{\p^{(k)}}{\Delta t_k} \bigg\|_M \leq Ch \, \bigg\|\frac{\p^{(k)}}{\Delta t_k} \bigg\|_M.
	\end{equation}

	Finally, for the third term of \eqref{eq:defect_inequality}, we have
	\begin{align*}
	M^{-1} \g_{T\N} - M^{-1} \g_{T\N}^{(k)}
	= \Pi_{T\N} (\widehat \f_t)\, M^{-1} \big( \g - \g^{(k)} \big) + \Big(\Pi_{T\N} (\widehat \f_t)- \Pi_{T\N} (\widehat \f^{(k)}) \Big) \, M^{-1}\g^{(k)}.
	\end{align*}
	By the mean-value theorem and the Hessian bound in the $M$-norm in \eqref{eq:D2E_bound_M}, the first term is bounded by $C|\tau_*|^{-2}\|\widehat{\f}_t-\widehat{\f}^{(k)}\|_M$. By the Lipschitz continuity of $\Pi_{T\N}$ and \eqref{eq:LS_bound_inf} at each vertex, the second term has the same bound. Thus, 
	\begin{equation} \label{eq:defect_inequality_3}
		\big\| M^{-1} \g_{T\N} - M^{-1} \g_{T\N}^{(k)} \big\|_M \leq  \frac{C}{|\tau_*|^2} \|\widehat{\f}_t-\widehat{\f}^{(k)}\|_M \leq Ch \bigg\|\frac{\p^{(k)}}{\Delta t_k} \bigg\|_M.
	\end{equation}

	As a consequence, substituting \eqref{eq:defect_inequality_1}, \eqref{eq:defect_inequality_2}, and \eqref{eq:defect_inequality_3} into \eqref{eq:defect_inequality}, we obtain
	\begin{align*}
		\|\r_\g\|_M 
		&\leq Ch \bigg\|\frac{\p^{(k)}}{\Delta t_k} \bigg\|_M.
	\end{align*}
	For sufficiently small $h$, the triangle inequality and \eqref{eq:defect_inequality_2} give
	\[
	\bigg\|\frac{\p^{(k)}}{\Delta t_k} \bigg\|_M \leq Ch \, \bigg\|\frac{\p^{(k)}}{\Delta t_k} \bigg\|_M +  \Big\| \partial_t \widehat \f_t\Big\|_M \leq 2 \Big\| \partial_t \widehat \f_t\Big\|_M 
	\]
	and hence 
	\[
	\|\r_\g\|_M \leq Ch \Big\| \partial_t \widehat \f_t\Big\|_M .
	\]
\end{proof}

\subsection{Error estimates via the velocity residual}
\label{sec:L2_velocity}

To compare the diffeomorphism $f_t$ with the simplicial map $\widehat f$ on $\M$, we define 
\begin{equation} \label{eq:composite_f}
\widehat f_\M := \widehat f \circ \Pi_\M^{-1} : \M \to \R^3, 
\end{equation}
We also collect the vertex values of $f_t$ as a matrix, denoted by 
\[
\f_t =
\begin{bmatrix}
	f_t(v_1)^\top \\
	\vdots\\
	f_t(v_m)^\top
\end{bmatrix} 
\in \R^{m \times 3}.
\]
Since the discrete authalic flow only controls $\partial_t \widehat \f$, we provide the following lemma to control the error from $\widehat f_\M$ to $f_T$.

\begin{lemma}  \label{lem:L2_bound_velocity}
	Suppose $\M$ is a closed, connected, compact surface and $\Mh$ is a shape-regular triangular mesh approximating it such that $\Pi_\M|_{\Mh}$ is bijective. Let $\widehat f$ be a simplicial map, with $\widehat f_0(v_i) = f_0(v_i)$, approximating the diffeomorphism $f_T$ along the flow $V_t$ in \eqref{eq:smooth-flow}. Then
	\begin{equation}   \label{eq:L2_bound_velocity}
	\|\widehat f_\M - f_T \|_{L^2(\M)}^2 \leq (1 + Ch^2) \bigg(2Te^{2CT} \int_0^T \| \partial_t \widehat \f_t - V_t(\widehat \f_t) \|_M^2 \,\d t + Ch^2 \bigg),
	\end{equation}
	where $V_t$ is evaluated at $\widehat \f_t$.
\end{lemma}

\begin{proof}
	For a triangle $\tau$, the barycentric coordinates imply 
	\begin{equation*}
		\int_\tau |\widehat f - f_T(\Pi_\M) |^2 \, \d A
		\leq 2\int_\tau \Big|\sum_{v_i \in \tau} \lambda_i (\widehat f_i - f_T(v_i)) \Big|^2 \, \d A + 2\int_\tau \Big| \sum_{v_i\in\tau} \lambda_i f_T(v_i) - f_T(\Pi_\M) \Big|^2 \, \d A.
	\end{equation*}
	By the barycentric identity~\eqref{eq:barycentric_identity}, the first term is bounded by 
	\[
	 \int_\tau \Big|\sum_{v_i \in \tau} \lambda_i (\widehat f_i - f_T(v_i)) \Big|^2 \, \d A
	 \leq \sum_{v_i \in \tau} |\widehat f_i - f_T(v_i)|^2  \int_\tau \lambda_i \, \d A
	 \leq \sum_{v_i \in \tau} \frac{|\tau|}{3} |\widehat f_i - f_T(v_i)|^2,
	\]
	whereas the second is bounded as 
	\begin{align*}
		\int_\tau \Big| \sum_{v_i\in\tau} \lambda_i f_T(v_i) - f_T(\Pi_\M) \Big|^2 \, \d A
		&\leq \sum_{v_i \in \tau} \int_\tau \lambda_i \Big| f_T(v_i) - f_T(\Pi_\M(x)) \Big|^2 \, \d A.
	\end{align*}
	Since $f_T$ is smooth on a compact surface, it is Lipschitz continuous, and thus
	\[
	\Big| f_T(v_i) - f_T(\Pi_\M(x)) \Big|^2 \leq C |v_i - \Pi_\M(x)|^2 \leq C \Big( |v_i-x|^2 + |x-\Pi_\M(x)|^2 \Big) \leq Ch^2
	\]
	by Corollary~\ref{cor:area_change}. So the second term is bounded by $C|\tau|h^2$ and consequently, by Corollary~\ref{cor:area_change} again, we obtain
	\begin{align}
		\|\widehat f_\M - f_T \|_{L^2(\M)}^2
		&= \int_{\Mh} |\widehat f - f_T(\Pi_\M) |^2\, J_{\Pi_\M} \, \d A 
		\leq (1 + Ch^2)\, \int_{\Mh} |\widehat f - f_T(\Pi_\M)|^2 \, \d A  \nonumber\\
		&\leq (1 + Ch^2)\, \sum_{\tau:\mathrm{triangles}} \bigg(2\sum_{v_i \in \tau} \frac{|\tau|}{3} |\widehat f(v_i) - f_T(v_i)|^2 + C|\tau|h^2 \bigg) \nonumber\\
		&\leq (1 + Ch^2) \, \big( 2\| \widehat \f_T - \f_T \|_M^2 + Ch^2 \big),
		\label{eq:L2_flow_bound}
	\end{align}
	where $\widehat \f_T$ is the matrix representation of $\widehat f$ approximating $f_T$.
	
	Next, we compare the vertex values driven by the velocities of the discrete and continuous flows
	\[
	\|\partial_t \widehat \f_t - \partial_t \f_t \|_M
	\leq \| \partial_t \widehat \f_t - V_t(\widehat \f_t) \|_M + \| V_t (\widehat \f_t) - V_t(\f_t) \|_M.
	\] 
	Since $V_t$ is smooth on a compact surface, it is Lipschitz continuous, and thus
	\[
	\| V_t (\widehat \f_t) - V_t(\f_t) \|_M \leq C \, \| \widehat \f_t - \f_t\|_M.
	\]
	Therefore, since the derivative of the norm is at most the norm of the derivative,
	\begin{align*}
		\partial_t \big( e^{-Ct} \, \| \widehat \f_t - \f_t\|_M \big)
		&\leq e^{-Ct} \Big( \| \partial_t \widehat \f_t - \partial_t\f_t \|_M - C\|\widehat \f_t - \f_t \|_M \Big)\\
		&\leq e^{-Ct} \| \partial_t \widehat \f_t - V_t(\widehat \f_t) \|_M 
		\leq \| \partial_t \widehat \f_t - V_t(\widehat \f_t) \|_M. 
	\end{align*}
	Hence, since $\widehat \f_0 = \f_0$, we obtain
	\[
	\| \widehat \f_T - \f_T\|_M \leq e^{CT} \int_0^T \| \partial_t \widehat \f_t - V_t(\widehat \f_t) \|_M \,\d t. 
	\]

	Finally, by the Cauchy--Schwarz inequality, 
	\[
	\| \widehat \f_T - \f_T\|_M^2 \leq Te^{2CT} \int_0^T \| \partial_t \widehat \f_t - V_t(\widehat \f_t) \|_M^2 \,\d t, 
	\]
	and by \eqref{eq:L2_flow_bound},
	\[
	\|\widehat f_\M - f_T \|_{L^2(\M)}^2 \leq (1 + Ch^2) \bigg(2Te^{2CT} \int_0^T \| \partial_t \widehat \f_t - V_t(\widehat \f_t) \|_M^2 \,\d t + Ch^2 \bigg).
	\]
	
\end{proof}

\section{Discrete relative entropy}
\label{sec:discrete_relative_entropy}

This result motivates us to estimate the right-hand side of \eqref{eq:L2_bound_velocity} using the framework of relative entropy~\cite[Chapter V]{Dafe16}. To illustrate its idea, we first demonstrate it on diffeomorphisms and then extend it to simplicial maps.

Let $\widetilde f:\M \to \N$ be an arbitrary diffeomorphism and diffuse along $\partial_t \widetilde f_t = -\tfrac{1}{2}\nabla\E_\rS$. We compare its area ratio $J_{\widetilde f_t}$ with $\rho_t = J_{f_t} \circ f_t^{-1}$ by the relative entropy
\begin{equation} \label{eq:relative_en}
X(\widetilde f_t, t) = \frac{1}{2} \int_\M (J_{\widetilde f_t} - \rho_t \circ \widetilde f_t)^2 \, \d A_\M.
\end{equation}
Its variation along the velocity $V_t = \rho_t \nabla \rho_t$, by the continuity equation, is
\begin{align}  
	\mathrm{D}_{V_t} X(\widetilde f_t, t) &:= \big( \partial_t + \mathrm{D}_{\widetilde f_t}[V_t] \big) X(\widetilde f_t, t) \nonumber\\
	&= \int_\M \big( \Div V_t \circ \widetilde f_t \big) (J_{\widetilde f} - \rho_t \circ \widetilde f_t)^2 \, \d A_\M \leq C  X(\widetilde f_t,t).  \label{eq:stable_term}
\end{align}
Therefore, by setting $r_{V_t}:= \partial_t \widetilde f_t - V_t$, the derivative with respect to $t$ is
\begin{align*}
\frac{\d}{\d t} X(\widetilde f_t(t), t) &= \big( \partial_t + \mathrm{D}_{\widetilde f_t}[V_t] \big) X(\widetilde f_t, t) +  \mathrm{D}_{\widetilde f_t}[r_{V_t}] X(\widetilde f_t, t)  \\
&\leq C X(\widetilde f_t, t) + \mathrm{D}_{\widetilde f_t}[r_{V_t}] X (\widetilde f_t, t).
\end{align*}
For the second term, we expand it as
 \begin{align*}
 	\mathrm{D}_{\widetilde f_t}[r_{V_t}] X (\widetilde f_t, t) &= \frac{1}{2}
 	\mathrm{D}_{\widetilde f_t} [r_{V_t}]  \Big( \E_\rS(\widetilde f_t) - 2\int_\M (\rho_t  \circ \widetilde f_t) \, J_{\widetilde f_t} \, \d A_\M + \int_\M (\rho_t \circ \widetilde f_t)^2 \, \d A_\M \Big).
 \end{align*}
Since $J_{\widetilde f_t} \d A_\M = \widetilde f_t^* \d A_\N$, the middle crossing term becomes
\begin{equation}  \label{eq:cross_term}
\int_\M (\rho_t \circ \widetilde f_t)\, J_{\widetilde f_t}\, \d A_\M = \int_\N \rho_t \,\d A_\N,
\end{equation}
which is independent of $\widetilde f$ and vanishes under differentiation. Therefore, we have
\begin{equation*} 
\mathrm{D}_{\widetilde f_t}[r_{V_t}] X (\widetilde f_t, t) = \langle - \partial_t \widetilde f_t + V_t, \, r_{V_t} \rangle = - \| r_{V_t}\|^2,
\end{equation*}
which implies
\[
\frac{\d}{\d t} X(\widetilde f_t(t), t) \leq C X - \| r_{V_t}\|^2
\]
Consequently, integrating gives
\begin{equation}  \label{eq:exp_grow}
X(\widetilde f_T, T) + \int_0^T \| r_{V_t}\|^2 \, \d t \leq e^{CT} X(\widetilde f_0,0).
\end{equation}
This suggests that, once we can find $X$ such that $r_{V_t} = \partial_t \widehat \f_t - V_t(\widehat \f_t)$, then the right-hand side of~\eqref{eq:L2_bound_velocity} is bounded with exponential growth by~\eqref{eq:exp_grow}.
However, such a framework cannot be extended directly, because on a triangular mesh, the area ratio is defined on a triangle whereas the variable is defined on the vertices.

Still, the discretization error is controllable. For any simplicial map $\widehat f:\Mh \to \R^3$ whose vertex values lie on $\N$, we use the normal vector with the magnitude of the area ratio,
\begin{equation}   \label{eq:btau}
	\widehat \brho_\tau = \frac{\btau}{|\tau|}, \qquad 
	\btau = \frac{1}{2} \big(\widehat f(v_j) - \widehat f(v_i) \big) \times \big(\widehat f(v_k) - \widehat f(v_i) \big)
\end{equation} 
and compare it with the corresponding vector on $\N$:
\begin{equation}  \label{eq:brho}
	\av{\brho}_\tau = \frac{1}{|\tau|} \int_\tau \brho\circ\widehat f \, \d A, \qquad \brho(x) = \kappa(x) \, \rho_t(y) \, n(y)
\end{equation} 
where $\kappa$ measures the deviation from $\N$:
\begin{equation*}
	\kappa(x)=\det\big(I+s\,\mathrm Dn(y)\big)^{-1}, \qquad x = y + s n(y), \quad y = \Pi_\N(x).
\end{equation*}
As a result, we define the discrete relative entropy as
\begin{equation}  \label{eq:discrete_relative_entropy}
	X(\widehat \f_t, t) = \frac{1}{2}\sum_{\tau:\mathrm{triangles}} |\tau| \big| \widehat \brho_\tau - \av{\brho}_\tau \big|^2.
\end{equation} 
Our aim is to follows the previous estimate while control the discretization error.

\subsection{Variational identities and estimates}
\label{sec:prop:relative_entropy}

Notice that the factor $\kappa$ is indeed designed for the role of the crossing term as in \eqref{eq:cross_term}, which can be eliminated under differentiation.

\begin{lemma}\label{lem:flux}
	Suppose $\Mh$ is a shape-regular mesh approximating a closed, connected, compact surface $\M$ such that $\Pi_\M|_{\Mh}$ is bijective. Let $\widehat f$ be a simplicial map on $\Mh$ such that $\widehat f(\Mh)$ lies in a tubular neighborhood of $\N$. Then
	\[
	\mathrm{D}_{\widehat \f} S (\widehat{\f}) [\boldsymbol{\xi}] = 0, \qquad 
	S(\widehat \f) = \sum_{\tau:\mathrm{triangles}} \btau \cdot \av{\brho}_\tau
	\]
	for all variations $\boldsymbol{\xi} \in \R^{m \times 3}$.
\end{lemma}

\begin{figure}[tb]
\centering
\begin{tabular}{c@{\hspace{1.2cm}}c}
\begin{tikzpicture}[x=1cm,y=1cm,font=\small,baseline=(current bounding box.center)]
 \coordinate (c) at (0,-3.2);
 \fill[gray!14] ($(c)+(64:3.45)$) arc[start angle=64,end angle=116,radius=3.45]
   -- ($(c)+(116:2.75)$) arc[start angle=116,end angle=64,radius=2.75] -- cycle;
 \draw[black!40] ($(c)+(55:3.1)$) arc[start angle=55,end angle=125,radius=3.1];
 \draw[black,line width=.8pt] ($(c)+(64:3.45)$) arc[start angle=64,end angle=116,radius=3.45];
 \draw[black,line width=.8pt] ($(c)+(64:2.75)$) arc[start angle=64,end angle=116,radius=2.75];
 \draw[black!70] ($(c)+(64:2.75)$) -- ($(c)+(64:3.45)$);
 \draw[black!70] ($(c)+(116:2.75)$) -- ($(c)+(116:3.45)$);
 \foreach \a in {72,82,90,98,108}
   \draw[->,black!55,>={Latex[length=1.2mm]}] ($(c)+(\a:2.88)$) -- ($(c)+(\a:3.33)$);
 \node[above] at ($(c)+(90:3.45)$) {$\int_D\rho_t$};
 \node[below] at ($(c)+(90:2.75)$) {$-\int_D\rho_t$};
 \node[black!60] at ($(c)+(129:3.1)$) {$\N$};
\end{tikzpicture}
&
\begin{tikzpicture}[x=1cm,y=1cm,font=\small,baseline=(current bounding box.center)]
 \coordinate (p)  at (0.2,0.3);
 \coordinate (pp) at (-0.3,1.0);
 \coordinate (qj) at (-1.7,-0.25);
 \coordinate (qk) at (1.8,-0.2);
 \foreach \x in {-1.2,-0.8,0.75,1.2}
   \draw[->,black!55,>={Latex[length=1.2mm]}] (\x,-0.6) -- (\x,1.35);
 \fill[gray!45,opacity=.6] (p)--(qj)--(qk)--cycle;
 \fill[gray!15,opacity=.6] (pp)--(qj)--(qk)--cycle;
 \draw[black,densely dashed,line width=.6pt] (qj)--(p)--(qk) (p)--(pp);
 \draw[black,line width=.8pt] (qj)--(qk)--(pp)--cycle;
 \fill (p) circle (1.3pt) node[below right=-1pt] {$p$};
 \fill (pp) circle (1.3pt) node[above left=0pt] {$p'$};
 \fill (qj) circle (1.2pt) node[left=1pt] {$q_j$};
 \fill (qk) circle (1.2pt) node[right=1pt] {$q_{j+1}$};
 \node at (-0.33,0.47) {$Q_j$};
 \node[black!70] at (1.2,1.55) {$\brho$};
\end{tikzpicture}
\end{tabular}
\caption{(a) Zero net flux of $\brho$ through a tube. (b) Zero net flux through each $Q_j$.}
\label{fig:shadow}
\end{figure}
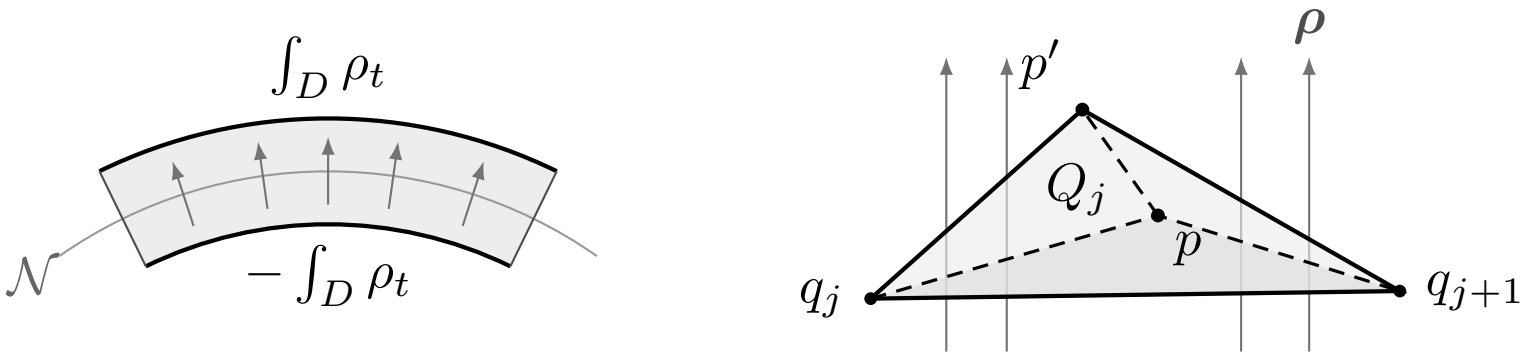

\begin{proof}
	Consider a small region $D \subset \N$ and its tube
	\[
	P = \big\{ y + s\, n(y) \, \mid\, y \in D,\; s_1 \leq s \leq s_2  \big\}.
	\]
	The field $\brho$ is parallel to the normal $n$, so its flux through the lateral sides is zero (see Figure~\ref{fig:shadow} (a)). In addition, since the area element of $\Pi_\N^{-1}(y) = y + s n(y)$ for $y\in\N$ is 
	\[
	\d A_{\Pi_\N^{-1}} = \det\big( I + s \mathrm{D} n(y) \big) \, \d A_\N,
	\]
	the flux through the base $\{y + s \, n(y)\}$ for some $s$ is
	\[
	\int_{y + s \, n(y)} \brho \cdot n \, \d A 
	= \int_D (\kappa \,\rho_t \,n) \cdot n \, \det\big( I + s \mathrm{D} n(y) \big) \, \d A_\N
	= \int_D \rho_t \, \d A_\N,
	\]
	which is independent of $s$. So, the fluxes through the top and bottom bases of the tube are $\int_D \rho_t \, \d A_\N$ and $-\int_D \rho_t \, \d A_\N$, respectively (see Figure~\ref{fig:shadow} (a)).
	As a result, the divergence theorem gives
	\[
	\int_P \Div \brho \, \d V = \int_D  \rho_t \, \d A_\N - \int_D \rho_t \, \d A_\N =0.
	\]
	Since $D$ and $s_1 < s_2$ are arbitrary, $\Div \brho = 0$ in the tubular neighborhood.
	
	Now we consider a perturbation of one vertex from $p := \widehat f_i$ to $p' := p + \xi$, and denote its neighboring vertices by $q_1, \ldots, q_d$ with $q_{d+1} = q_1$ (see Figure~\ref{fig:shadow} (b)). We define the flux through a triangle $\tau$ as 
	\[
	\Psi ( \tau) = \int_{\tau} \brho \cdot n \, \d A = \btau \cdot \av{\brho}_\tau.
	\]
	Let $\btau^\xi$ and $\av{\brho}_\tau^\xi$ be the vectors perturbed by $\xi$. Then
	\begin{align*}
		\mathrm{D}_{\widehat \f} S(\widehat \f)[\xi] 
		= \sum_{\tau:\mathrm{triangles}} \Big( \btau^\xi \cdot \av{\brho}_\tau^\xi - \btau \cdot \av{\brho}_\tau \Big)
		= \sum_{j=1}^d \Big( \Psi ([p',q_j, q_{j+1}]) - \Psi ([p,q_j, q_{j+1}]) \Big)
	\end{align*}
	Consider the tetrahedron $Q_j = [p,p',q_j,q_{j+1}]$. Its oriented boundary is 
	\[
	\partial Q_j = [p',q_j,q_{j+1}] - [p,q_j,q_{j+1}] + [p,p',q_{j+1}] - [p,p',q_{j}].
	\]
	So the total flux through all $\partial Q_j$ is
	\begin{align*}
		\sum_{j=1}^d \Psi(\partial Q_j )
		&= \sum_{j=1}^d \Big(\Psi( [p',q_j,q_{j+1}]) - \Psi([p,q_j,q_{j+1}]) + \Psi([p,p',q_{j+1}]) - \Psi([p,p',q_{j}]) \Big)\\
		&=\sum_{j=1}^d \Big(\Psi( [p',q_j,q_{j+1}]) - \Psi([p,q_j,q_{j+1}]) \Big)
		= \mathrm{D}_{\widehat \f} S(\widehat \f)[\xi].
	\end{align*}
	Consequently, since $\Div \brho =0$, the divergence theorem gives
	\[
	0 = \sum_{j=1}^d \int_{Q_j} \Div \brho \, \d V = \sum_{j=1}^d \Psi(\partial Q_j ) = \mathrm{D}_{\widehat \f} S(\widehat \f)[\xi].
	\]
	Since $\xi$ is an arbitrary perturbation of any vertex $p = \widehat f_i$, this completes the proof.
\end{proof}

Next, we verify whether inequality \eqref{eq:stable_term} still holds for the discrete relative entropy \eqref{eq:discrete_relative_entropy}. Notice that the area element of a surface is defined per point, whereas the area ratio of a mesh is defined per triangle.
To make sure the error is bounded, we introduce the assumption:
\begin{equation}  \label{eq:cap}
	h_\tau:= \mathrm{diam} \big( \widehat{f}(\tau) \big) \leq C \, \mathrm{diam}(\tau), \quad \forall \tau: \mathrm{triangles},
\end{equation}
which allows us to provide the following lemma.

\begin{lemma} \label{lem:transport}
	Let $\Mh$ be a shape-regular triangular mesh approximating a closed, connected, compact surface $\M$ such that $\Pi_\M|_{\Mh}$ is bijective. We assume that the simplicial map $\widehat f:\Mh \to \R^3$ satisfies \eqref{eq:cap}. Then, for sufficiently small $h$,
	\[
	\big| \mathrm{D}_{V_t} X(\widehat \f_t, t) \big| \leq C \big( X(\widehat \f_t, t) + h^2 \big),\qquad 
	\mathrm{D}_{V_t}:= \partial_t + \mathrm{D}_{\widehat{\f}_t}[V_t].
	\]
\end{lemma}

\begin{proof}
	Choose a triangle $\tau = [v_i, v_j, v_k]$ and write $\widehat f_i = \widehat f(v_i)$. We extend $V_t$ to the tubular neighborhood by $V_t\circ\Pi_\N$, which agrees with $V_t$ at the vertices. Since $\widehat f_i, \widehat f_j \in \N$ and $|\widehat f_j - \widehat f_i| \leq h_\tau$, the Taylor expansion gives
	\begin{align*}
		V_t(\widehat f_j) - V_t(\widehat f_i) &= \mathrm{D} V_t(\widehat f_i) (\widehat f_j-\widehat f_i) + R_j, \quad \|R_j\|\leq C h_\tau^2,\\
		V_t(\widehat f_k) - V_t(\widehat f_i) &= \mathrm{D} V_t(\widehat f_i) (\widehat f_k-\widehat f_i) + R_k, \quad \|R_k\|\leq C h_\tau^2.
	\end{align*}
	Substituting them into the derivative of $\btau$ in \eqref{eq:btau} gives
	\begin{align*}
		\mathrm{D} \btau [V_t]
		&= \frac{1}{2} \Big( \big( V_t(\widehat f_j) - V_t(\widehat f_i) \big) \times \big(\widehat f_k - \widehat f_i\big) +  \big(\widehat f_j - \widehat f_i\big) \times \big( V_t(\widehat f_k) - V_t(\widehat f_i) \big) \Big)\\
		&= \frac{1}{2} \Big( \big(\mathrm{D} V_t(\widehat f_i) (\widehat f_j-\widehat f_i) \big)\times(\widehat f_k-\widehat f_i) + (\widehat f_j-\widehat f_i) \times \big( \mathrm{D} V_t(\widehat f_i) (\widehat f_k-\widehat f_i) \big) \Big)\\
		&\qquad+ \frac{1}{2} \Big( R_j \times (\widehat f_k-\widehat f_i) + (\widehat f_j-\widehat f_i) \times R_k \Big).
	\end{align*}
	The residual term is bounded by $C h_\tau^3$ since $\|R_j\| \leq C h_\tau^2$ and $|\widehat f_k-\widehat f_i| \leq h_\tau$. Moreover, the first term is 
	\[
	B_{V_t} \,\btau = 
	\frac{1}{2} \Big( \big(\mathrm{D} V_t(\widehat f_i) (\widehat f_j-\widehat f_i) \big)\times(\widehat f_k-\widehat f_i) + (\widehat f_j-\widehat f_i) \times \big( \mathrm{D} V_t(\widehat f_i) (\widehat f_k-\widehat f_i) \big) \Big), 
	\]
	where $B_{V_t} = (\tr \mathrm{D} V_t(\widehat f_i)) I - \mathrm{D} V_t(\widehat f_i)^\top$. Dividing by the source area $|\tau|$, we obtain
	\begin{equation} \label{eq:transport_1}
	\mathrm{D}_{V_t} \widehat \brho_\tau = B_{V_t} \widehat \brho_\tau + R_\tau, \qquad \|R_\tau\| \leq C \frac{h_\tau^3}{|\tau|} \leq C\, \mathrm{diam}(\tau) \leq C h,
	\end{equation}
	where we used \eqref{eq:cap} and $|\tau| \geq c\, \mathrm{diam}(\tau)^2$.

	On the other hand, the continuity equation for $\rho_t$ gives
	\[
	\partial_t \rho_t + V_t \cdot \nabla \rho_t = \rho_t \, \Div V_t.
	\]
	For $\brho = \rho_t n$ on $\N$ by \eqref{eq:brho}, we have
	\begin{align*}
		(\partial_t + V_t \cdot \nabla )\brho
		=  (\partial_t \rho_t + V_t \cdot \nabla \rho_t )n + \rho_t \, \mathrm{D}_{V_t} n
		= \rho_t \,\big( (\Div V_t)\, n + \mathrm{D}_{V_t} n \big).
	\end{align*}
	Since $\Div V_t  = \tr \mathrm{D} V_t$ and $\mathrm{D}_{V_t} n = -\mathrm{D} V_t^\top n$, on $\N$,
	\begin{equation} \label{eq:rho_B_n}
	(\partial_t + V_t \cdot \nabla )\brho = \rho_t \big( (\tr \mathrm{D} V_t)\, n - \mathrm{D} V_t^\top n \big) = \rho_t B_{V_t} \, n = B_{V_t} \brho.
	\end{equation}
	Notice that \eqref{eq:rho_B_n} holds only on $\N$. For the average $\av{\brho}_\tau$, points leave $\N$, so only the vertices move with $V_t(\widehat f_i)$, and we use the barycentric coordinates of $x \in \tau$:
	\[
	\mathrm{D}_{V_t} \av{\brho}_\tau
	= \frac{1}{|\tau|} \int_\tau \bigg( \partial_t + \Big(\sum_{v_i\in\tau} \lambda_i V_t(\widehat f_i) \Big) \cdot \nabla \bigg)  \brho \circ \widehat f \, \d A.
	\]
	Every point of $\widehat f(\tau)$ lies within $h_\tau$ of $\widehat f_i$, and $\partial_t \brho$, $\mathrm{D} \brho$ and $V_t$ are Lipschitz continuous. Hence, we have
	\[
	\bigg( \partial_t + \Big(\sum_{v_i\in\tau} \lambda_i V_t(\widehat f_i) \Big) \cdot \nabla \bigg) \brho \circ \widehat f
	 = \big( \partial_t+ V_t(\widehat f_i)\cdot \nabla\big) \brho(\widehat f_i)+R_\tau,\quad\|R_\tau\| \leq Ch_\tau. 
	\]
	In addition, since $\|\brho(\widehat f_i) - \av{\brho}_\tau\| \leq Ch_\tau$, substituting \eqref{eq:rho_B_n} into the above gives
	\begin{equation} \label{eq:transport_2}
		\mathrm{D}_{V_t} \av{\brho}_\tau = B_{V_t} \brho(\widehat f_i) + R_\tau = B_{V_t} \av{\brho}_\tau + R'_\tau, \qquad \|R'_\tau\| \leq C h_\tau.
	\end{equation}
	
	Finally, subtracting \eqref{eq:transport_2} from \eqref{eq:transport_1} and using $h_\tau \leq Ch$ give
	\[
	\mathrm{D}_{V_t} (\widehat \brho_\tau - \av{\brho}_\tau) 
	= B_{V_t}(\widehat \brho_\tau - \av{\brho}_\tau) + R_\tau'',\qquad R''_\tau = R_\tau - R'_\tau, \quad \|R_\tau''\|\leq C h.
	\]
	As a consequence, since $\|B_{V_t}\| \leq C$ by Lemma~\ref{lem:density}, summing over all triangles gives
	\begin{align*}
	\big|\mathrm{D}_{V_t} X\big| &= \bigg| \sum_{\tau:\mathrm{triangles}} |\tau| \,\big( \widehat \brho_\tau - \av{\brho}_\tau\big) \cdot \Big(  B_{V_t}(\widehat \brho_\tau - \av{\brho}_\tau)  + R_\tau'' \Big) \bigg| \\
	&\leq C X + \bigg( \sum_{\tau:\mathrm{triangles}} |\tau| \, \big| \widehat \brho_\tau - \av{\brho}_\tau\big|^2 \bigg)^{1/2} \bigg( \sum_{\tau:\mathrm{triangles}} |\tau| \, \|R''_\tau\|^2 \bigg)^{1/2} \\
	&\leq CX + \sqrt{2X}\, Ch \leq C ( X + h^2)
	\end{align*}
	by the Cauchy--Schwarz inequality and Young's inequality $\sqrt{X}h \leq \tfrac{1}{2} (X + h^2)$.
\end{proof}

Finally, since $\av{\brho}_\tau$ is defined by the average of the area ratio on the smooth patch corresponding to the image $\widehat f(\tau)$, its derivative is controlled by the velocity $V_t$ on the vertices with controllable error.

\begin{lemma}  \label{lem:brno_stable_error}
	Let $\Mh$ be a shape-regular triangular mesh approximating a closed, connected, compact surface $\M$ such that $\Pi_\M|_{\Mh}$ is bijective. Assume that the simplicial map $\widehat f:\Mh \to \R^3$ satisfies \eqref{eq:cap}. Then, 
	\[
	\frac{1}{2}\mathrm{D}_{\widehat{\f}} \bigg( \sum_{\tau:\mathrm{triangles}}|\tau|\, |\av{\brho}_\tau|^2 \bigg) [\boldsymbol\xi] \leq \langle V_t(\widehat \f_t), \, \boldsymbol\xi \rangle_M + C h\, \|\boldsymbol\xi\|_M,
	\]
	for all $\boldsymbol\xi\in\R^{m\times3}$ whose rows are tangent to $\N$ at the vertices.
\end{lemma}

\begin{proof}
	Fix a triangle $\tau$. We write $\xi_i$ for the row of $\boldsymbol\xi$ at $v_i$, and let $\xi = \sum_{v_i\in\tau} \lambda_i \xi_i$. Since moving the vertices along $\boldsymbol\xi$ moves the point $\widehat f(x)$ along $\xi(x)$, we have
	\[
	\frac{1}{2} \mathrm{D}_{\widehat \f} \Big( |\tau| \, |\av{\brho}_\tau |^2 \Big) [\boldsymbol\xi] 
	= |\tau| \, \av{\brho}_\tau  \cdot \mathrm{D}_{\widehat \f} \av{\brho}_\tau [\boldsymbol\xi]
	= \int_\tau \av{\brho}_\tau \cdot \Big(\mathrm{D} \brho(\widehat f) \, \xi \Big) \, \d A.
	\]
	Since $\brho$ is Lipschitz continuous,
	\begin{align*}
		\int_\tau \av{\brho}_\tau \cdot \Big(\mathrm{D} \brho(\widehat f) \, \xi \Big) \, \d A
		&\leq \int_\tau  \brho(\widehat f) \cdot \Big(\mathrm{D} \brho(\widehat f) \, \xi \Big) \, \d A + C h_\tau |\tau| \max_{v_i\in\tau} |\xi_i|\\
		&= \int_\tau \tfrac{1}{2} \nabla |\brho (\widehat f)|^2 \cdot \xi \, \d A + C h_\tau |\tau| \max_{v_i\in\tau} |\xi_i|.
	\end{align*}
	Then, by the barycentric identity~\eqref{eq:barycentric_identity},
	\begin{align*}
		\int_\tau \tfrac{1}{2} \nabla |\brho (\widehat f)|^2 \cdot \xi \, \d A 
		&\leq \sum_{v_i \in \tau} \frac{|\tau|}{3}\, \tfrac{1}{2} \nabla |\brho(\widehat f_i)|^2 \cdot \xi_i + C h_\tau |\tau| \max_{v_i\in\tau} |\xi_i|.
	\end{align*}
	In addition, the tangential component of $\tfrac{1}{2} \nabla |\brho (\widehat f_i)|^2$ is $\rho_t \nabla_\N \rho_t(\widehat f_i) = V_t(\widehat f_i)$. So taking the sum over all triangles with $h_\tau \leq Ch$, we obtain
	\begin{align*}
		\frac{1}{2}\mathrm{D}_{\widehat{\f}} \bigg( \sum_{\tau:\mathrm{triangles}}|\tau|\, |\av{\brho}_\tau|^2 \bigg) [\boldsymbol\xi]
		&\leq \sum_{\tau:\mathrm{triangles}} \bigg( \sum_{v_i \in \tau} \frac{|\tau|}{3}\, V_t(\widehat f_i) \cdot \xi_i + C h_\tau |\tau| \max_{v_i\in\tau} |\xi_i|\bigg)\\
		&\leq \sum_{v_i:\mathrm{vertex}} M_{ii}\, V_t(\widehat f_i) \cdot \xi_i + C h \sum_{v_i:\mathrm{vertex}} M_{ii} |\xi_i| \\
		&\leq \langle V_t (\widehat \f_t), \, \boldsymbol\xi \rangle_M + C h \|\boldsymbol\xi\|_M. 
	\end{align*}
\end{proof}

\section{Main convergence results}
\label{sec:main}
We now collect all results above to estimate the discrete relative entropy $X(\widehat \f_t, t)$ in \eqref{eq:discrete_relative_entropy}. We denote the velocity residual at the vertex values $\widehat \f_t$ as
\begin{equation*}  
\r_{V_t} := \partial_t \widehat \f_t - V_t(\widehat \f_t)
\end{equation*}
and provide our main theorem.

\begin{theorem}  \label{thm:main}
	Let $\Mh$ be a shape-regular triangular mesh approximating a closed, connected, compact surface $\M$ such that $\Pi_\M|_{\Mh}$ is bijective. Suppose the simplicial map $\widehat f$ on $\Mh$, with $\widehat f_0(v_i) = f_0(v_i)$, satisfies \eqref{eq:cap} on $[0,T]$. For sufficiently small $h$,
	\begin{equation}\label{eq:budget}
	\sup_{t\leq T} X(\widehat{\f}_t, t) + \int_0^T \|\r_{V_t}\|^2_M \, \d t \leq C e^{CT} \,h^2
	\end{equation}
	provided that $\Delta t_k \leq c h|\tau_*|^2$ in which $\tau_* = \argmin|\tau|$.
\end{theorem}

\begin{proof}
	Taking the derivative of $X$ in \eqref{eq:discrete_relative_entropy} along $\r_{V_t}$ gives
	\begin{align}
		 &\mathrm{D}_{\widehat \f_t} X(\widehat \f_t, t)[\r_{V_t}]
		 = \mathrm{D}_{\widehat \f_t} \bigg( \frac{1}{2} \sum_{\tau:\mathrm{triangles}}|\tau| \big| \widehat \brho_\tau - \av{\brho}_\tau \big|^2 \bigg) [\r_{V_t}]  \nonumber\\
		 &= \tfrac{1}{2} \mathrm{D}_{\widehat \f_t}E_\rS(\widehat \f) [\r_{V_t}] 
		 - \mathrm{D}_{\widehat\f_t} \bigg(\sum_{\tau:\mathrm{triangles}}\btau\cdot \av{\brho}_\tau \bigg) [\r_{V_t}] 
		 + 	\tfrac{1}{2}\mathrm{D}_{\widehat{\f_t}} \bigg( \sum_{\tau:\mathrm{triangles}}|\tau|\, |\av{\brho}_\tau|^2 \bigg) [\r_{V_t}].
		 \label{eq:main_1}
	\end{align}
	Since $\nabla \tfrac{1}{2} E_\rS = \g$ and $\r_{V_t}$ lies in the tangent plane, Lemma~\ref{lem:step} gives
	\begin{equation}\label{eq:main_2}
	\tfrac{1}{2} \mathrm{D}_{\widehat \f_t}E_\rS(\widehat \f) [\r_{V_t}] 
	=\langle \g_{T\N}, \r_{V_t} \rangle
	=\langle M^{-1}\g_{T\N}, \r_{V_t} \rangle_M
	=-\langle \partial_t \widehat \f_t - \r_\g, \r_{V_t} \rangle_M.
	\end{equation}
	The second term is eliminated by Lemma~\ref{lem:flux},
	\begin{equation}
	\mathrm{D}_{\widehat\f_t} \bigg(\sum_{\tau:\mathrm{triangles}}\btau\cdot \av{\brho}_\tau \bigg) [\r_{V_t}]  
	= \mathrm{D}_{\widehat\f_t} S(\widehat \f) [\r_{V_t}]   = 0,
	\end{equation}
	whereas the third term is bounded by Lemma~\ref{lem:brno_stable_error},
	\begin{equation}\label{eq:main_3}
	\tfrac{1}{2}\mathrm{D}_{\widehat{\f_t}} \bigg( \sum_{\tau:\mathrm{triangles}}|\tau|\, |\av{\brho}_\tau|^2 \bigg) [\r_{V_t}]
	\leq \langle V_t(\widehat \f), \, \r_{V_t} \rangle_M + Ch \, \| \r_{V_t}\|_M
	\end{equation}
	Hence, substituting \eqref{eq:main_2}--\eqref{eq:main_3} into \eqref{eq:main_1} gives
	\begin{equation*}
		\mathrm{D}_{\widehat \f_t} X(\widehat \f_t, t)[\r_{V_t}]
		\leq - \| \r_{V_t}\|_M^2 + \langle \r_\g, \r_{V_t} \rangle_M + Ch \, \| \r_{V_t}\|_M.
	\end{equation*}
	So, by the above estimate and Lemma~\ref{lem:transport}, we obtain
	\begin{align}
		\frac{\d}{\d t} X(\widehat \f_t(t), t)
		&= \mathrm{D}_{V_t} X(\widehat \f_t, t) +  \mathrm{D}_{\widehat \f_t} X(\widehat \f_t, t)[\r_{V_t}] \nonumber\\
		&\leq C(X+h^2) - \| \r_{V_t}\|_M^2 + \langle \r_\g, \r_{V_t} \rangle_M + Ch \, \| \r_{V_t}\|_M. \label{eq:main_4}
	\end{align}
	
	We then estimate the term involving the inner product. By the Cauchy--Schwarz inequality and Lemma~\ref{lem:step}, we have
	\[
	\big| \langle \r_\g, \r_{V_t} \rangle_M \big| \leq \| \r_\g\|_M \, \|\r_{V_t}\|_M \leq Ch \|\partial_t \widehat \f_t\|_M \, \|\r_{V_t}\|_M .
	\]
	In addition, the triangle inequality gives $\|\partial_t \widehat \f_t\|_M \leq \|\r_{V_t}\|_M + \| V_t(\widehat \f_t)\|_M$, so
	\begin{equation}\label{eq:main_5}
	\big| \langle \r_\g, \r_{V_t} \rangle_M \big| \leq  Ch \|\r_{V_t}\|_M^2 + Ch \| V_t(\widehat \f_t)\|_M \, \|\r_{V_t}\|_M.  
	\end{equation}
	The second term can be estimated by Young's inequality
	\[
	\big( \tfrac{1}{2}\|\r_{V_t}\|_M \big)\, \big( 2\,Ch \| V_t(\widehat \f_t)\|_M  \big)
	\leq \tfrac{1}{8} \|\r_{V_t}\|_M^2 + 2 \,C^2 h^2  \| V_t(\widehat \f_t)\|_M^2
	\]
	By choosing $h$ such that $Ch \leq \tfrac{1}{8}$, \eqref{eq:main_5} is thus reduced to 
	\begin{equation}\label{eq:main_6}
	\big| \langle \r_\g, \r_{V_t} \rangle_M \big| \leq \tfrac{1}{4} \|\r_{V_t}\|_M^2 + C h^2  \| V_t(\widehat \f_t)\|_M^2
	\end{equation}
	
	For the rightmost term of \eqref{eq:main_4}, we use Young's inequality again,
	\begin{equation}\label{eq:main_7}
	\big(\tfrac{1}{\sqrt{2}} \|\r_{V_t}\|_M \big) \,\big(\sqrt{2} \,Ch \big)
	\leq \tfrac{1}{4} \|\r_{V_t}\|_M^2 + C^2h^2.
	\end{equation}
	As a result, substituting \eqref{eq:main_6} and \eqref{eq:main_7} into \eqref{eq:main_4}, we obtain
	\[
	\frac{\d}{\d t} X(\widehat \f_t, t) +  \frac{1}{2} \|\r_{V_t}\|_M^2 \leq C(X + h^2)  + Ch^2\| V_t(\widehat \f_t)\|_M^2.
	\]
	Since $\| V_t\|\leq C$ by Lemma~\ref{lem:density}, the integration from $0$ to $T$ then gives
	\begin{equation} \label{eq:main_8}
		X(\widehat \f_T, T) + \frac{1}{2} \int_0^T \|\r_{V_t}\|_M^2 \, \d t \leq e^{CT} \Big( X(\widehat \f_0,0) + Ch^2 T\Big).
	\end{equation}
	
	It remains to estimate the initial value $X(\widehat \f_0,0)$. Since $\widehat f_i \in \N$, by \eqref{eq:brho}, we have
	\[
	\brho(\widehat f_i) = \rho_0 (f_0(v_i)) \, n(f_0(v_i)) = J_{f_0}(v_i) \, n(f_0(v_i)),
	\] 
	Since $\brho$ is Lipschitz continuous, $|\av{\brho}_\tau - \brho(\widehat f_i)| \leq Ch_\tau$, and hence
	\begin{equation} \label{eq:main_9}
	\av{\brho}_\tau = J_{f_0}(v_i) \, n(f_0(v_i)) + R_\tau, \quad \|R_\tau\| \leq Ch.
	\end{equation}
	On the other hand, since the vertices lie on $\M$, $\widehat f_0$ interpolates $f_0 \circ \Pi_\M$ at the vertices, and the cross product in an orthonormal basis of $\tau$ satisfies
	\[
	\widehat \brho_\tau = \partial_1 \widehat f \times \partial_2 \widehat f 
	= \partial_1 (f_0 \circ \Pi_\M)(v_i) \times \partial_2 (f_0 \circ \Pi_\M)(v_i) + R_\tau', \quad \|R_\tau'\|\leq Ch. 
	\]
	Moreover, since $J_{f_0 \circ \Pi_\M} = (J_{f_0} \circ \Pi_\M) \, J_{\Pi_\M}$ and $|J_{\Pi_\M} - 1|\leq Ch^2$ by Corollary~\ref{cor:area_change},
	\begin{equation} \label{eq:main_10}
	\widehat \brho_\tau = J_{f_0}(v_i) \, n(f_0(v_i))  + R_\tau'', \quad \|R_\tau''\|\leq Ch. 
	\end{equation}
	Hence, \eqref{eq:main_9} and \eqref{eq:main_10} give
	\[
	\big| \widehat \brho_\tau(\widehat f_0) - \av{\brho}_\tau (\widehat f_0) \big|^2 
	= \big| R_\tau'' - R_\tau \big|^2 \leq Ch^2.
	\]
	Consequently, we obtain
	\begin{equation} \label{eq:main_11}
	X(\widehat\f_0, 0) = \tfrac{1}{2} \sum_{\tau:\mathrm{triangles}} |\tau| \big| \widehat \brho_\tau(\widehat f_0) - \av{\brho}_\tau (\widehat f_0) \big|^2 \leq Ch^2,
	\end{equation}
	which concludes the claim \eqref{eq:budget} by \eqref{eq:main_8}, which holds with $T$ replaced by any $t\le T$.
\end{proof}

As a consequence, by setting the time $T$ properly, we have the convergence of the discrete authalic flow toward the area-preserving diffeomorphism.

\begin{theorem} \label{thm:conv}
	Let $\Mh$ be a shape-regular triangular mesh approximating a closed, connected, compact surface $\M$ such that $\Pi_\M|_{\Mh}$ is bijective. Let $\widehat f:\Mh \to \R^3$ be a simplicial map with $\widehat f_0(v_i) = f_0(v_i)$, such that $\Delta t_k\leq c\,h|\tau_*|^2$, and suppose that \eqref{eq:cap} holds on $[0,T]$. For sufficiently small $h$,
	\begin{enumerate}
		\item Let $f_\infty$ be the area-preserving diffeomorphism in Theorem~\ref{thm:smooth}. Then
		\begin{equation} \label{eq:conv_1}
		\big\| \widehat f_\M - f_\infty \big\|_{L^2(\M)}^2 + \big\| J_{\widehat f} - 1 \big\|_{L^2(\Mh)}^2 \leq C e^{CT}h^2+ Ch^2 + Ce^{-cT}.
		\end{equation}
		\item In particular, if we set $T = \gamma \log(1/h)$ for some sufficiently small $\gamma>0$, then
		\begin{equation} \label{eq:conv_2}
		\big\| \widehat f_\M - f_\infty \big\|_{L^2(\M)} + 
		\big\| J_{\widehat f} - 1 \big\|_{L^2(\Mh)} \;\longrightarrow \;0,
		\end{equation}
		as $h \to 0$.
	\end{enumerate}
\end{theorem}

\begin{proof}
	By Lemma~\ref{lem:L2_bound_velocity} and Theorem~\ref{thm:main}, we have
	\begin{align*}
	\big\| \widehat f_\M - f_T \big\|_{L^2(\M)}^2
	&\leq (1+Ch^2) \bigg( 2T e^{2CT} \int_0^T \|\partial_t \widehat \f_t - V_t(\widehat \f_t) \|^2_M \, \d t + Ch^2 \bigg)\\
	&\leq (1+Ch^2) \Big( 2T e^{2CT} \, Ce^{CT}h^2 + Ch^2 \Big)\\
	& \leq C e^{CT}h^2+ Ch^2.
	\end{align*}
	Since $\|f_T - f_\infty\|_{L^2(\M)} \leq Ce^{-cT}$ by Theorem~\ref{thm:smooth}, the triangle inequality gives the estimate for the first term of \eqref{eq:conv_1}. 
	For the second term of \eqref{eq:conv_1}, for a triangle $\tau = [v_i,v_j,v_k]$, the triangle inequality gives
	\[
	\big| |\widehat \brho_\tau| - 1 \big| \leq 
	\big| |\widehat \brho_\tau| - |\av{\brho}_\tau| \big|  + \big| |\av{\brho}_\tau| - |\brho(\widehat f_i)| \big|  + \big| |\brho(\widehat f_i)|- 1 \big|. 
	\]
	Since $\brho = \rho_t n$ on $\N$, the last term equals $|\rho_T - 1|$, which is bounded by $C e^{-cT}$ by Lemma~\ref{lem:density}. In addition, the reverse triangle inequality gives
	\[
	\big| |\widehat \brho_\tau| - |\av{\brho}_\tau| \big| \leq \big| \widehat \brho_\tau - \av{\brho}_\tau \big|,\qquad 
	\big| |\av{\brho}_\tau| - |\brho(\widehat f_i)| \big| \leq \big| \av{\brho}_\tau - \brho(\widehat f_i) \big|.
	\]
	Since $\brho$ is smooth on a compact surface, it is Lipschitz continuous, so the right one is bounded by $Ch_\tau$. By the assumption $h_\tau \leq C h$ and Theorem~\ref{thm:main},
	\begin{align*}
		\big\| J_{\widehat f} - 1 \big\|_{L^2(\Mh)}^2 
		&= \sum_{\tau:\mathrm{triangles}} |\tau| \big| |\widehat \brho_\tau| - 1 \big|^2 \\
		&\leq C X(\widehat \f_T, T) + Ch^2 + C e^{-cT}
		\leq C e^{CT}h^2 + Ch^2 + Ce^{-cT}.
	\end{align*}
	In particular, if $T = \gamma \log(1/h)$, then
	\[
	h^2\,e^{CT} = h^2\,\big(e^{\log(1/h)} \big)^{C\gamma} = h^{2-C\gamma} \to 0,\qquad 
	e^{-cT} = h^{c\gamma} \to 0
	\]
	for sufficiently small $\gamma>0$, which proves \eqref{eq:conv_2}.
\end{proof}

\footnotesize
\bibliographystyle{abbrv}
\bibliography{reference}

\end{document}